\documentclass[a4paper,reqno,hidelinks]{amsart}

\usepackage{amsmath,amssymb,amsfonts,amsthm,mathtools}%
\usepackage{enumerate}
\usepackage{xspace}
\usepackage{booktabs}
\usepackage[a4paper, margin=2.5cm]{geometry}

\newtheorem{theorem}{Theorem}[section]
\newtheorem{lemma}[theorem]{Lemma}
\newtheorem{proposition}[theorem]{Proposition}
\newtheorem{corollary}[theorem]{Corollary}

\theoremstyle{definition}
\newtheorem{definition}[theorem]{Definition}

\theoremstyle{remark}
\newtheorem{remark}[theorem]{Remark}

\newcommand{\N}{\mathbb{N}}

\newcommand{\Q}{\mathbb{Q}}
\newcommand{\R}{\mathbb{R}}

\newcommand{\cclass}[1]{\textup{\textsf{#1}}}
\newcommand{\Ptime}{\cclass{P}}
\newcommand{\NP}{\cclass{NP}}
\newcommand{\FPT}{\cclass{FPT}}
\newcommand{\XP}{\cclass{XP}}
\newcommand{\Wone}{\cclass{W[1]}}

\newcommand{\WP}{\cclass{W[P]}}
\newcommand{\paraNP}{\text{para-NP}}

\newcommand{\pname}[1]{\textsc{#1}}
\newcommand{\Clique}{\pname{Clique}\xspace}
\newcommand{\WCS}{\pname{Weighted Circuit Satisfiability}\xspace}
\newcommand{\kLI}{\pname{$k$-Linear Inequalities}\xspace}

\newcommand{\kALLI}{\pname{$k$-Alternative Linear Inequalities}\xspace}

\usepackage{tcolorbox}
\tcbuselibrary{skins,breakable}

\newlength{\paramlabelwidth}
\newtcolorbox{paramproblemBox}{
  enhanced,
  breakable,
  sharp corners,
  frame hidden,
  borderline west={0.6pt}{0pt}{black, shorten <=4pt, shorten >=4pt},
  colback=white,
  opacityback=1,
  boxsep=0pt,
  left=0.8em,    
  right=0pt,
  top=0pt,
  bottom=0pt,
  top=0.4\baselineskip,
  bottom=0.4\baselineskip,
  before skip=\medskipamount,
  after skip=\medskipamount
}

\newcommand{\paramfield}[2]{%
  \par\noindent
  \hangindent=\dimexpr\paramlabelwidth+1em\relax
  \hangafter=1
  \makebox[\paramlabelwidth][l]{\textit{#1}}%
  \hspace{1em}#2\par
}

\newcommand{\paramproblem}[3]{%
  \par\medskip
  \begin{paramproblemBox}
    #1\par\smallskip
    \paramfield{Instance:}{#2}
    \paramfield{Question:}{#3}
  \end{paramproblemBox}%
  \par\medskip
}
\newcommand{\NF}{\ensuremath{\textup{NF}}}          % natural form lower level
\newcommand{\SF}{\ensuremath{\textup{SF}}}          % standard form lower level
\newcommand{\NFp}{\ensuremath{\textup{NF}_{+}}}     % natural form with y >= 0 (not counted in m_f)
\newcommand{\opt}{\textup{opt}}                     % optimistic scenario
\newcommand{\pes}{\textup{pes}}                     % pessimistic scenario
\newcommand{\BLP}[2]{\ensuremath{(\textup{BLP}^{#2}_{#1}})}

\newcommand{\Yfeas}{Y}        % Y(x): follower's feasible set
\newcommand{\Psiopt}{\Psi}    % Psi(x): follower's optimal set

\DeclareMathOperator{\rank}{rank}
\DeclareMathOperator{\conv}{conv}
\DeclareMathOperator*{\argmin}{arg\,min}

\newcommand{\st}{\text{s.t.}}
\newcommand{\enc}[1]{\langle #1\rangle}   % encoding length
\newcommand{\copies}[2]{\left(#1\right)^{#2}} % system with every inequality repeated #2 times
\newenvironment{smatrix}
{\left(\begin{smallmatrix}}{\end{smallmatrix}\right)}

\newcommand{\newres}{\ensuremath{^{\star}}}    % new result of this paper
\newcommand{\derived}{\ensuremath{^{\dagger}}} % consequence of known results via Sect. 2.3

\usepackage[numbers,sort&compress]{natbib}
\usepackage{mathtools}
\usepackage{arydshln}
\usepackage{orcidlink}
\usepackage{doi}

\makeatletter
\newcommand{\affillist}{}
\newcommand{\affil}[2]{%
  \g@addto@macro\affillist{\textsuperscript{#1}#2\par}}
\let\oldsetabstract\@setabstract
\def\@setabstract{%
  {\centering\footnotesize\bigskip\affillist}%
  \oldsetabstract}
\makeatother

\makeatletter
\renewcommand{\paragraph}{\@startsection{paragraph}{4}%
  {0pt}{6pt plus 2pt}{-0.5em}{\normalfont\bfseries}}
\makeatother

\newcommand{\abstractkeywords}[1]{%
  \par\bigskip\noindent\textbf{Keywords.} #1}

\makeatletter
\renewcommand{\section}{\@startsection{section}{1}%
  {0pt}{1.5\linespacing plus \linespacing}{0.5\linespacing}%
  {\normalfont\Large\scshape}}
\makeatother

\begin{document}
\renewcommand{\arraystretch}{1.3} % Change spacing above lines in tabular

\let\WriteBookmarks\relax
\def\floatpagepagefraction{1}
\def\textpagefraction{.001}

\title{Parameterized Complexity of Bilevel Linear Optimization}
\author[C. Buchheim]{Christoph Buchheim\textsuperscript{1}\,\orcidlink{0000-0001-9974-404X}}

\author[L. T. Duer]{Lowig T. Duer\textsuperscript{*1}\,\orcidlink{0009-0002-1990-4029}}

\affil{1}{Department of Mathematics, TU Dortmund University, Vogelpothsweg 87, 44227 Dortmund, Germany}
\thanks{\textsuperscript{*}Corresponding author. Email:
  \href{mailto:lowig.duer@tu-dortmund.de}{\texttt{lowig.duer@tu-dortmund.de}}\nopunct}

\begin{abstract}
Bilevel linear optimization is $\NP$-hard in general, but recent work has identified the dimensions of the follower's problem as a source of tractability:
the problem can be solved in polynomial time for every fixed number of follower constraints and, in the optimistic scenario, for every fixed number of follower variables.
We refine these results from the viewpoint of parameterized complexity.
If the follower's linear program is given in natural form, i.e., with inequality constraints and free variables, the problem is fixed-parameter tractable with respect to the number of follower constraints in both the optimistic and the pessimistic scenario.
In contrast, the optimistic problem is $\WP$-complete with respect to the number of follower variables, so that the known polynomial-time algorithms for a fixed number of follower variables cannot be turned into fixed-parameter algorithms unless $\FPT=\WP$.
For a follower's linear program in standard form, the roles of the two parameters are interchanged in the optimistic scenario:
the problem is fixed-parameter tractable with respect to the number of follower variables and~$\WP$-hard with respect to the number of follower constraints.
We complement these results by investigating the dimension or the dual dimension of the follower's problem as a further parameter.
Our results show that the form of the follower's linear program, usually regarded as a matter of convenience, is
decisive for the parameterized complexity of bilevel linear optimization.
\abstractkeywords{Bilevel optimization $\cdot$ Linear programming $\cdot$ Parameterized complexity $\cdot$ Fixed-parameter tractability $\cdot$ W-hierarchy}
\end{abstract}

\maketitle

%% =====================================================================
%% Section 1: Introduction
%% =====================================================================
\section{Introduction}\label{sec:intro}

Bilevel optimization models hierarchical decision processes in which a leader first decides and a follower then optimizes in response to the leader's decision;
see~\cite{Colson2007Bileveloverview,Beck_Ljubic-Schmidt_2027_prepublication} for surveys of models, applications, and solution methods.
Already the simplest class, in which both the leader's and the follower's problem are linear programs, is intractable:
bilevel linear optimization is $\NP$-hard~\cite{Jeroslow1985polynomial,BenAyedBlair1990difficulties}, even strongly $\NP$-hard~\cite{Hansen1992branch}, while its decision version belongs to~$\NP$~\cite{Buchheim2023BilevelInNP}.
If the follower's problem has several optimal solutions, one distinguishes between the optimistic scenario, in which the follower chooses an optimal solution that is best for the leader, and the pessimistic scenario, in which the follower acts against the leader~\cite{Wiesemann2013pessimistic}.

Since bilevel linear optimization is hard in general, it is natural to ask which structural parameters make it tractable. Restricting the leader does not help:
the problem remains $\NP$-hard even if the leader controls a single variable~\cite{Sugishita2026IPCO}.
Restricting the follower, however, does. In the optimistic scenario, the problem is solvable in polynomial time for every fixed number~$n_f$ of follower variables for a lower level in natural form~\cite{LiuSpencer1995few,Deng1998BilevelNPhard}.
Recently, Ketkov and Prokopyev~\cite{ketkov2025notecomplexitybilevellinear} showed that the problem is solvable in polynomial time for every fixed number~$m_f$ of follower constraints in both scenarios, whereas the pessimistic problem is strongly $\NP$-hard for a fixed number of follower variables, all for a lower level in natural form with nonnegative variables.
In all positive cases, the fixed parameter enters the exponent of the resulting bound on the running time, thus proving only the existence of $\XP$-algorithms.
This raises the question whether the dependence on the parameter can be separated from the dependence on the input size, i.e., whether the problem is fixed-parameter tractable with respect to~$n_f$ or $m_f$.
Moreover, it remains unclear whether these results hold independently of the form of the bilevel linear problem, and particularly of the lower-level LP.
Recent studies suggest that the form of the lower level can be crucial for complexity questions regarding bilevel optimization~\cite{BuchheimDuer2025inverse}.

\paragraph{Contributions.}
We give a fine-grained parameterized complexity analysis of bilevel linear optimization with respect to parameters of the follower's problem:
the number~$n_f$ of follower variables, the number~$m_f$ of follower constraints, and the parameters $m_f-\rank(B_f)$ and $n_f-\rank(B_f)$, which we call the dual dimension and the dimension of the follower's problem, respectively; here, $B_f$ is the follower's constraint matrix.
We distinguish between the optimistic and the pessimistic scenario and, crucially, between a follower's problem in natural form and in standard form.
Our main results are the following; see Table~\ref{tab:results} for an overview.
\begin{itemize}
  \item For a follower's problem in natural form, the problem is \FPT{} with
 respect to~$m_f$ in both scenarios (Theorems~\ref{th:nf-opt-m-fpt} and~\ref{th:nf-pes-m-fpt}). 
 or the pessimistic scenario, this strengthens the polynomial-time result of~\cite{ketkov2025notecomplexitybilevellinear}.
  \item With respect to~$n_f$, the optimistic problem in natural form is $\WP$-complete, even without leader and coupling constraints (Theorem~\ref{th:nf-opt-n-wp}).
  Hence, the known polynomial-time algorithms for fixed~$n_f$ cannot be turned into \FPT-algorithms unless $\FPT=\WP$.
  \item For a follower's problem in standard form, the roles of the parameters are interchanged:
  the problem is \FPT{} with respect to~$n_f$ in both scenarios (Theorem~\ref{th:sf-n-fpt}), whereas it is $\WP$-hard with respect to~$m_f$ (Theorem~\ref{th:sf-m-wp}).
  \item For the dual dimension in natural form and the dimension in standard form, we obtain $\XP$-algorithms and $\WP$-hardness in the optimistic scenario (Theorems~\ref{th:nf-opt-m-n-xp} and~\ref{th:sf-opt-n-m-xp}, Corollaries~\ref{cor:nf-m-n} and~\ref{cor:sf-n-m}), and, for the dual dimension in natural form, also in the pessimistic scenario (\mbox{Theorem}~\ref{th:nf-pess-m-n-xp}, Corollary~\ref{cor:nf-m-n}).
  For the dimension in standard form we prove \paraNP-hardness in the pessimistic scenario (Corollary~\ref{cor:sf-n-m}).
  \item As an auxiliary result, we show that a natural variant of the $\WP$-complete problem \kLI remains $\WP$-complete (Lemma~\ref{lem:kadd} in Appendix~\ref{app:aux}), and we provide additional results on {normalizations} and transformations between different forms of the follower's problem that preserve the relevant parameters (Section~\ref{subsec:prelim-norm}).
\end{itemize}
Taken together, our results show that the form of the follower's linear program, which is usually regarded as a matter of convenience, is decisive for the parameterized complexity of bilevel linear optimization.
We explain this by the structure of the follower's bases: what matters is the size of the ground set from which bases are chosen, i.e., the number of constraints in natural form and the number of variables in standard form.

\paragraph{Outline.}
Section~\ref{sec:prelim} introduces bilevel linear programs, necessary notions from parameterized complexity, and normalizations of the follower's problem.
Sections~\ref{sec:nf} and~\ref{sec:sf} contain our results for a follower's problem in natural and in standard form, respectively.
Section~\ref{sec:conclusion} summarizes and discusses the results.
Appendix~\ref{app:aux} contains auxiliary results on systems of linear inequalities and on Boolean circuits.

%% =====================================================================
%% Section 2: Preliminaries
%% =====================================================================
\section{Preliminaries}\label{sec:prelim}

This section fixes the notation for bilevel linear programs
(Section~\ref{subsec:prelim-blp}), recalls important notions from parameterized
complexity theory together with the auxiliary problems used in our reductions
(Section~\ref{subsec:prelim-pc}), and collects normalizations of the
follower's problem and transformations between its different forms
(Section~\ref{subsec:prelim-norm}).

\paragraph{Notation.}
For $m\in\N$, let $[m]\coloneqq\{1,\dots,m\}$. For a matrix $M\in\Q^{m\times n}$
and index sets $I\subseteq[m]$, $J\subseteq[n]$, we denote by $M_{(I)}$ the
submatrix consisting of the rows indexed by~$I$, by $M_{(i)}$ the $i$-th row
of~$M$ (a row vector), and by $M_{[J]}$ the submatrix consisting of the
columns indexed by~$J$.
For a vector $v\in\Q^m$, $v_I$ is the subvector
indexed by~$I$. Inequalities between vectors are meant componentwise.

%% ---------------------------------------------------------------------
\subsection{Bilevel linear programs}\label{subsec:prelim-blp}
%% ---------------------------------------------------------------------

Let an instance of bilevel linear optimization be given by dimensions $n_\ell, n_f, m_\ell, m_c,m_f\in\N$ and rational data
\begin{align*}
  & c_\ell\in\Q^{n_\ell},\quad d_\ell,d_f\in\Q^{n_f},\quad
  A_\ell\in\Q^{m_\ell\times n_\ell},\quad b_\ell\in\Q^{m_\ell},\\
  & A_c\in\Q^{m_c\times n_\ell},\quad B_c\in\Q^{m_c\times n_f},\quad b_c\in\Q^{m_c},\quad
  A_f\in\Q^{m_f\times n_\ell},\quad B_f\in\Q^{m_f\times n_f},\quad b_f\in\Q^{m_f}.
\end{align*}
The \emph{leader} (upper level) decides on $x\in\R^{n_\ell}$, the
\emph{follower} (lower level) responds with $y\in\R^{n_f}$. For a given leader
decision~$x$, the follower's feasible set is either given in \emph{natural form},
\begin{equation}\label{eq:Y-NF}
  \Yfeas^{\NF}(x)\coloneqq\{y\in\R^{n_f}\mid A_fx+B_fy\le b_f\},
\end{equation}
or in \emph{standard form},
\begin{equation}\label{eq:Y-SF}
  \Yfeas^{\SF}(x)\coloneqq\{y\in\R^{n_f}\mid A_fx+B_fy= b_f,\ y\ge 0\}.
\end{equation}
In both cases, the follower solves the linear program
$\min\{d_f^\top\bar y\mid \bar y\in\Yfeas(x)\}$ with
$\Yfeas\in\{\Yfeas^{\NF},\Yfeas^{\SF}\}$, and we denote its set of optimal
solutions by
\begin{equation}\label{eq:Psi}
  \Psiopt(x)\coloneqq\argmin\{d_f^\top\bar y\mid \bar y\in\Yfeas(x)\}\subseteq\R^{n_f}.
\end{equation}
In particular, $\Psiopt(x)=\emptyset$ if the follower's problem is infeasible
or unbounded. We call $A_\ell x\le b_\ell$ the $m_\ell$ \emph{leader
constraints}, $A_cx+B_cy\le b_c$ the $m_c$ \emph{coupling constraints}, and $A_fx+B_fy\le b_f$ (or $A_fx+B_fy=b_f$, respectively) the~$m_f$
\emph{follower constraints}. In the standard form, the nonnegativity
constraints $y\ge 0$ are not counted in~$m_f$.

If the follower's problem has several optimal solutions, i.e., if~$|\Psi(x)|\ge 2$, the outcome for the
leader can depend on which of them is realized. As usual, we distinguish two
scenarios:
In the
\emph{optimistic} scenario, the follower chooses an optimal solution that is
best for the leader. In the \emph{pessimistic} scenario, the follower is
assumed to act against the leader: all optimal solutions of the follower's
problem must satisfy the coupling constraints, and among them, one
maximizing the leader's objective term $d_\ell^\top y$ is
realized~\cite{Wiesemann2013pessimistic}. In summary, we obtain the following definition.

\begin{definition}[Bilevel linear programs]\label{def:blp}
  Let $\Yfeas\in\{\Yfeas^{\NF},\Yfeas^{\SF}\}$. The \emph{optimistic bilevel
  linear program}
  is
  \begin{equation}\label{eq:blp-opt}\tag{BLP$^{\opt}$}
    \begin{array}{ll}
      \min\limits_{x,y} & c_\ell^\top x+d_\ell^\top y\\[0.5ex]
      \st & A_\ell x\le b_\ell\\
          & A_cx+B_cy\le b_c\\
          & y\in\Psiopt(x),
    \end{array}
  \end{equation}
  and the \emph{pessimistic bilevel linear program}
  is
  \begin{equation}\label{eq:blp-pes}\tag{BLP$^{\pes}$}
    \begin{array}{ll}
      \min\limits_{x} & c_\ell^\top x+\sup\limits_{y\in\Psiopt(x)}d_\ell^\top y\\[0.5ex]
      \st & A_\ell x\le b_\ell\\
          & \Psiopt(x)\neq\emptyset\\
          & A_cx+B_cy\le b_c\quad\text{for all }y\in\Psiopt(x).
    \end{array}
  \end{equation}
  In both scenarios, a point satisfying the constraints is called a
  \emph{feasible solution}. In the optimistic scenario, a feasible solution
  $(x,y)$ contains the follower's reaction~$y$; in the pessimistic scenario,
  a feasible solution~$x$ does not contain it, since all optimal reactions of
  the follower are taken into account by construction.
  We add the subscript $\NF$ or~$\SF$ if the form of the follower's problem
  is specified, e.g., $\BLP{\NF}{\opt}$;
  the plain label~$\BLP{}{}$
  refers to all forms and scenarios.
\end{definition}

All complexity statements in this paper refer to
the following decision versions.

\begin{definition}[Decision versions]\label{def:blp-decision}
  Let an instance of $\BLP{}{}$ and some $\theta\in\Q$ be given. In the optimistic scenario, decide whether there
  exists a feasible solution $(x,y)$ with $c_\ell^\top x+d_\ell^\top
  y\le\theta$. In the pessimistic scenario, decide
  whether there exists a feasible solution~$x$ with $c_\ell^\top
  x+\sup_{y\in\Psiopt(x)}d_\ell^\top y\le\theta$.
\end{definition}

The leader and coupling constraints are always assumed to be given in natural
form, independently of the form of the follower's problem. The following
remark collects elementary reformulations that are used throughout the paper.

\begin{remark}\label{rem:reformulations}
  \begin{enumerate}[(a)]
  \item In $\BLP{\NF}{}$, the leader constraints $A_\ell x\le b_\ell$ may
    equivalently be added to the follower constraints. Indeed, if $x$
    violates them, the follower's problem becomes infeasible, so that~${\Psiopt(x)=\emptyset}$ and~$x$ is infeasible in both scenarios; otherwise,
    the follower's feasible set remains unchanged.
    This increases~$m_f$ by~$m_\ell$ and is used only when $m_f$ is not part
    of the parameter.
  \item In the optimistic scenario, the form of the leader and coupling
    constraints does not influence the complexity. In the pessimistic scenario,
    however, coupling inequalities cannot simply be transformed into
    equations: a slack variable could neither be controlled by the leader,
    since the slack is only determined after the follower's decision, nor by
    the follower, since a pessimistic follower would never choose a feasible
    slack. Conversely, every coupling equation can be written as two
    inequalities, so that the natural form is no restriction.
  \item In the decision versions, the leader's objective can be moved
    entirely into the coupling constraints: we add the coupling constraint
    $c_\ell^\top x+d_\ell^\top y\le\theta$ and replace $c_\ell$ and~$d_\ell$
    by zero. In the optimistic scenario, the equivalence is immediate. In
    the pessimistic scenario, the new coupling constraint holds for all~$y\in\Psiopt(x)$ if and only if~    $c_\ell^\top x+\sup_{y\in\Psiopt(x)}d_\ell^\top y\le\theta$.
    This increases~$m_c$ by one, and the decision version then only asks
    for feasibility.
  \end{enumerate}
\end{remark}

\paragraph{Parameters.}
We consider parameters that describe the follower's problem: the number~$n_f$
of follower variables, the number~$m_f$ of follower constraints, and the
parameters
\[
  m_f-\rank(B_f)\ \text{ for } \BLP{\NF}{}
  \qquad\text{and}\qquad
  n_f-\rank(B_f)\ \text{ for } \BLP{\SF}{}.
\]
By Lemmas~\ref{lem:sf-normal} and~\ref{lem:nf-normal} below, we may assume
in natural form that~$\rank(B_f)=n_f\le m_f$ and in standard form that~${\rank(B_f)=m_f\le n_f}$. Then, in natural form, every basis of the follower's linear
program consists of $n_f$ follower constraints, and $m_f-\rank(B_f)=m_f-n_f$
is the number of follower constraints outside a basis. It equals the
dimension of the affine subspace $\{\lambda\in\R^{m_f}\mid
B_f^\top\lambda=d_f\}$ containing the feasible set of the follower's dual
problem, and we call it the \emph{dual dimension} of the follower's problem.
In standard form, every basis consists of $m_f$ columns of~$B_f$, and~$n_f-\rank(B_f)=n_f-m_f$ is the number of nonbasic variables, which equals the
dimension of the affine subspace~$\{y\in\R^{n_f}\mid B_fy=b_f-A_fx\}$; we call
it the \emph{dimension} of the follower's problem.
The leader's dimensions~$n_\ell$ and~$m_\ell$ and the number~$m_c$ of coupling constraints are never assumed to be bounded.

%% ---------------------------------------------------------------------
\subsection{Parameterized complexity}\label{subsec:prelim-pc}
%% ---------------------------------------------------------------------

We briefly recall the notions needed in this paper and refer
to~\cite{downey2013fundamentals,flum2006parameterized} for details. A
\emph{parameterized problem} is a pair~$(Q,\kappa)$ of a decision problem~$Q$
and a polynomial-time computable \emph{parameterization}~$\kappa$ that maps
every instance~$I$ to a number $\kappa(I)$. All parameters considered for~$\BLP{}{}$, including $\rank(B_f)$, can be computed in polynomial time.

A parameterized problem $(Q,\kappa)$ is \emph{fixed-parameter tractable}, and
belongs to the class~$\FPT$, if it can be decided in time
$f(\kappa(I))\cdot\enc{I}^{O(1)}$ for some computable function~$f$,
where~$\enc{I}$ denotes the binary encoding length of~$I$. It belongs
to the class~$\XP$ if it can be decided in time~$f(\kappa(I))\cdot\enc{I}^{f(\kappa(I))}$ for some computable function~$f$;
thus, problems in~$\XP$ are solvable in polynomial time for every fixed value
of the parameter, but the degree of the polynomial may depend on the latter. An
\emph{\FPT-reduction} from $(Q,\kappa)$ to~$(Q',\kappa')$ is a mapping~$R$
from instances to instances such that $I\in Q$ if and only if $R(I)\in Q'$,
$R(I)$ can be computed in time $f(\kappa(I))\cdot\enc{I}^{O(1)}$, and
$\kappa'(R(I))\le g(\kappa(I))$, for computable functions~$f$ and~$g$.
Both~$\FPT$ and~$\XP$ are closed under \FPT-reductions.
The class~$\WP$ consists of all parameterized problems that are~\FPT-reducible to \WCS (defined below)~\cite{flum2006parameterized}, and the
class~$\Wone$ consists of all parameterized problems that are \FPT-reducible
to \Clique, where the parameter is the size of the clique~\cite{downey2013fundamentals}. 
These classes are
related by
\[\FPT\subseteq\Wone\subseteq\WP\subseteq\XP,\]
see~\cite{downey2013fundamentals,flum2006parameterized}. A parameterized
problem is \emph{$\mathcal{C}$-hard} for a class~$\mathcal{C}$ if every
problem in~$\mathcal{C}$ is \FPT-reducible to it, and
\emph{$\mathcal{C}$-complete} if it additionally belongs to~$\mathcal{C}$. It
is conjectured that $\FPT\neq\Wone$; under this assumption, no $\Wone$-hard
or $\WP$-hard problem belongs to~$\FPT$. Finally, we call a parameterized
problem \emph{\paraNP-hard} if it is $\NP$-hard already for some fixed value
of the parameter; this is the standard sufficient condition for
\paraNP-hardness in the sense of~\cite{flum2006parameterized}.
Unless~$\Ptime=\NP$, a \paraNP-hard problem does not belong to~$\XP$, and in
particular not to~$\FPT$.

Our reductions use two different parameterized problems. To state the first, let a
\emph{Boolean circuit} be defined by input gates~$X_1,\dots,X_q$, further gates labeled
by~$\neg$, $\wedge$, or~$\vee$, and one output gate; the \emph{weight} of an
assignment to~$X_1,\dots,X_q$ is the number of inputs set to~$1$.

\paramproblem{\WCS}
  {Boolean circuit~$C$; parameter $k\in\N$.}
  {Does $C$ have a satisfying assignment of weight exactly~$k$?}

\noindent
By definition of~$\WP$, the problem \WCS is $\WP$-complete~\cite{flum2006parameterized}.

The second source problem is concerned with systems of linear inequalities that are \emph{numbered}, i.e.,
their inequalities carry fixed indices. For a numbered system~$L$ with
inequalities indexed by~$[m]$ and~$J\subseteq[m]$, we denote by $L[J]$ the
subsystem of inequalities with indices in~$J$.

\paramproblem{\kALLI}
  {Numbered systems
  \[L_1\colon(\gamma^{(i)})^\top v\le g_i, ~i\in[m_1], \quad
       L_2\colon (\alpha^{(j)})^\top v\le a_j, ~j\in[m], \quad
       L_3\colon (\beta^{(j)})^\top v\le b_j, ~j\in[m]
   \]
   of rational linear inequalities in variables $v\in\R^p$, where $L_2$ and~$L_3$ share
   the index set~$[m]$; parameter~$k\in\N$.}
  {Is there a set~$J\subseteq[m]$ with $|J|=k$ such that
   $L_1\cup L_2[J]\cup L_3[[m]\setminus J]$ is feasible?}

\noindent
Thus, regarding \kALLI, for every index $j\in[m]$, exactly one of the $j$-th
inequalities of~$L_2$ or~$L_3$ is imposed, and the
former is imposed for exactly $k$ indices. In Appendix~\ref{app:aux}, we derive
from the $\WP$-completeness of \kLI~\cite{abrahamson1989,abrahamson1995wp}
that \kALLI is $\WP$-complete as well (Lemma~\ref{lem:kadd}). Moreover, our
$\WP$-hardness proofs use a standard encoding of Boolean circuits by a
system~$L_C(u,\omega)$ of linear inequalities, which is given in
Lemma~\ref{lem:circuit}.

%% ---------------------------------------------------------------------
\subsection{Normalization and transformations between forms}\label{subsec:prelim-norm}
%% ---------------------------------------------------------------------

The following two lemmas show that we may assume
$\rank(B_f)=m_f\le n_f$ for a follower's problem in standard form,
and~${\rank(B_f)=n_f\le m_f}$ for a problem in natural form. While this is easy to see for single-level LPs, the proofs for bilevel linear programs require more care.

\begin{lemma}\label{lem:sf-normal}
  Any bilevel linear program with a lower-level problem in standard form can
  be equivalently reformulated in the same form with $\rank(B_f)=m_f\le n_f$.
  The reformulation has polynomial size in the original formulation.
\end{lemma}

\begin{proof}
  Assume that $\rank(B_f)<m_f$, which in particular holds if $m_f>n_f$. Then
  the rows of~$B_f$ are linearly dependent, and after reordering the rows,
  the follower's problem can be written as
  \begin{align}
    \min_y\quad & d_f^\top y \nonumber\\
    \st\quad    & B_f'y=b_f'-A_f'x \label{eq:sfn-4}\\
                & \bar\beta^\top y=\bar b-\bar\alpha^\top x \label{eq:sfn-2}\\
                & y\ge 0, \nonumber
  \end{align}
  with $B_f'\in\Q^{(m_f-1)\times n_f}$ and $\bar\beta\in\Q^{n_f}$ such that
  $\bar\beta=(B_f')^\top\rho$ for some $\rho\in\Q^{m_f-1}$.
  Then every $(x,y)$ satisfying~\eqref{eq:sfn-4} also satisfies
  $\bar\beta^\top y=\rho^\top B_f'y=\rho^\top(b_f'-A_f'x)$. Hence, given
  \eqref{eq:sfn-4}, constraint~\eqref{eq:sfn-2} holds if and only if
  \begin{equation}\label{eq:sfn-3}
    \bar b-\bar\alpha^\top x=\rho^\top(b_f'-A_f'x).
  \end{equation}
  Since~\eqref{eq:sfn-3} is linear in~$x$, we can replace~\eqref{eq:sfn-2}
  by~\eqref{eq:sfn-3}, and the follower's problem remains an equivalent
  linear program. Moreover, \eqref{eq:sfn-3} does not depend on~$y$, and it
  is necessary for the upper-level problem, since its violation renders the
  follower's problem infeasible, so that $\Psiopt(x)=\emptyset$ in both
  scenarios. For all~$x$ satisfying~\eqref{eq:sfn-3}, the follower's feasible
  set is unchanged.
  Thus, \eqref{eq:sfn-3} can be moved to the leader constraints (as two
  inequalities), resulting in a follower's problem with one constraint less
  and the same rank of~$B_f$. Inductively, we eliminate follower constraints
  until $\rank(B_f)=m_f$, which implies $m_f\le n_f$. The vector~$\rho$ can be
  computed by Gaussian elimination, and every matrix~$B_f'$ arising is a row
  submatrix of the original~$B_f$; hence the reformulation has polynomial
  size.
\end{proof}

\begin{lemma}\label{lem:nf-normal}
  Any bilevel linear program with a lower-level problem in natural form can
  be equivalently reformulated in the same form with $\rank(B_f)=n_f\le m_f$.
  The reformulation has polynomial size in the original formulation.
\end{lemma}

\begin{proof}
  Assume that $\rank(B_f)<n_f$, which in particular holds if $n_f>m_f$. Then
  the columns of~$B_f$ are linearly dependent, and after reordering the
  variables,
  the follower's problem can be written as
  \begin{align*}
    \min_y\quad & (d')^\top\tilde y + \bar\delta y_{n_f}\\
    \st\quad    & B_f'\tilde y + \bar\beta y_{n_f} \leq b_f-A_fx,
  \end{align*}
  with $B_f'\in\Q^{m_f\times(n_f-1)}$,
  $\bar\beta\in\Q^{m_f}$, and $d'\in\Q^{n_f-1}$, $\bar\delta\in\Q$, such that
  $\bar\beta$ is a linear combination of the columns of~$B_f'$.
  We distinguish two cases.

  \emph{Case 1:} there exists $\rho\in\Q^{n_f-1}$ with $B_f'\rho=\bar\beta$
  and $(d')^\top\rho\neq\bar\delta$.
  Then the direction $r\coloneqq(\rho,-1)$
  satisfies~$B_fr=0$ and~$d_f^\top r\neq 0$.
  Hence, for every fixed~$x$, the follower's problem is either infeasible or
  unbounded in direction $r$ or~$-r$, so that $\Psiopt(x)=\emptyset$ and the
  bilevel problem is infeasible in both scenarios. It can thus be replaced by
  any infeasible instance of the same form.

  \emph{Case 2:} $(d')^\top\rho=\bar\delta$ for all $\rho\in\Q^{n_f-1}$ with
  $B_f'\rho=\bar\beta$. Fix one such~$\rho$. The linear map~${\pi:\R^{n_f}\to\R^{n_f-1}}$ with~$(\tilde y,y_{n_f})\mapsto\tilde y+y_{n_f}\rho$ is surjective and
  satisfies $B_f'\pi(y)=B_fy$ and $(d')^\top\pi(y)=d_f^\top y$ for all
  $y\in\R^{n_f}$.
  Hence~$\pi$ maps the follower's feasible set onto
  $\{y'\in\R^{n_f-1}\mid A_fx+B_f'y'\le b_f\}$ and preserves the objective,
  so that we obtain~$\Psiopt(x)=\pi^{-1}(\Psiopt'(x))$, where $\Psiopt'(x)$ denotes the
  set of optimal solutions of ${\min\{(d')^\top y'\mid A_fx+B_f'y'\le b_f\}}$.
  Thus, the follower variable $y_{n_f}$ can be deleted from the lower-level
  problem, the new follower variable being $y'\in\R^{n_f-1}$. In the upper
  level, we have to distinguish between the two scenarios.

  In the optimistic scenario, we introduce additional leader variables
  $\gamma,\zeta\in\R^{n_f-1}$ and $z\in\R$, the coupling constraints
  $y'=\gamma+\zeta$, and the leader constraints $B_f'\zeta=z\bar\beta$, and
  substitute $y$ by $(\gamma,z)$ in the leader's objective and in the coupling
  constraints.
  Indeed, if $(x,y)$ with $y=(\tilde y,y_{n_f})$ is a feasible solution of
  the original problem, then~$y'\coloneqq\pi(y)\in\Psiopt'(x)$, and
  $\gamma\coloneqq\tilde y$, $z\coloneqq y_{n_f}$, $\zeta\coloneqq
  y_{n_f}\rho$ satisfy the new constraints with $(\gamma,z)=y$. Conversely,
  let $(x,\gamma,\zeta,z,y')$ be feasible for the new problem and set~$y\coloneqq(\gamma,z)$.
  Then~$B_fy=B_f'\gamma+z\bar\beta=B_f'y'$. Moreover, we have~$(d')^\top\zeta=z\bar\delta$: for $z\neq 0$, this follows from Case~2
  applied to $\zeta/z$, and for $z=0$, we have $\zeta\in\ker B_f'$, while
  Case~2 implies that $d'$ is orthogonal to $\ker B_f'$. Hence
  $d_f^\top y=(d')^\top y'$, so that $y\in\Psiopt(x)$, and both objective
  values coincide.

  In the pessimistic scenario, consider the coupling constraint
  $(A_c)_{(j)}x+(B_c')_{(j)}\tilde y+(\beta_c)_jy_{n_f}\le(b_c)_j$ with~$B_c=(B_c'\ \beta_c)$. We decide whether $(B_c')_{(j)}\rho=(\beta_c)_j$ for
  every $\rho\in\R^{n_f-1}$ with $B_f'\rho=\bar\beta$. If this is not the
  case, then the follower can always choose an optimal solution that violates
  this coupling constraint, so that the upper-level problem is infeasible.
  Indeed, for such~$\rho$, the direction $r:=(\rho,-1)$ satisfies $B_fr=0$
  and $d_f^\top r=0$, so the line through any~$y\in\Psiopt(x)$ in
  direction~$r$ lies in~$\Psiopt(x)$, and the left-hand side of the coupling
  constraint is unbounded from above on this line.
  Otherwise, we have~$(B_c')_{(j)}\pi(y)=(B_c)_{(j)}y$ for all~$y$, so that the
  variable $y_{n_f}$ can be deleted from the coupling constraint by
  replacing~$(B_c)_{(j)}$ by $(B_c')_{(j)}$, and the problem remains
  equivalent. Similarly, writing $d_\ell=(d_\ell',\delta_\ell)$, we decide
  whether~$(d_\ell')^\top\rho=\delta_\ell$ for all $\rho$ with
  $B_f'\rho=\bar\beta$. If so, $y_{n_f}$ can be deleted from the leader's
  objective. Otherwise, the follower can always choose an optimal solution
  such that the leader's objective value is arbitrarily large, so that no
  feasible solution has a finite objective value, and the instance is
  equivalent to an infeasible one.

  In both scenarios, the result is an equivalent problem whose lower level
  has one variable less, the same number~$m_f$ of constraints, and the same
  rank of the follower's constraint matrix. Inductively, we can eliminate
  follower variables until $\rank(B_f)=n_f$, which implies $n_f\le m_f$. All
  case distinctions are linear-algebra tests, and every matrix $B_f'$ arising
  is a column submatrix of the original~$B_f$; hence the reformulation has
  polynomial size.
\end{proof}

\begin{remark}\label{rem:normal-params}
  The reformulations of Lemmas~\ref{lem:sf-normal} and~\ref{lem:nf-normal}
  can be computed in polynomial time. The reformulation of
  Lemma~\ref{lem:sf-normal} does not change~$n_f$, $\rank(B_f)$, $m_c$, or
  the objective functions, and it does not increase~$m_f$. The reformulation
  of Lemma~\ref{lem:nf-normal} does not change~$m_f$ or~$\rank(B_f)$ and does
  not increase~$n_f$; it does not change~$m_c$ in the pessimistic scenario,
  but it increases $n_\ell$ and~$m_c$ in the optimistic scenario. In
  particular, none of the parameters $n_f$ and $n_f-\rank(B_f)$ for
  $\BLP{\SF}{}$, and $m_f$ and $m_f-\rank(B_f)$ for $\BLP{\NF}{}$, increases.
  Consequently, for $\BLP{\NF}{}$ the parameters $m_f$ and~$m_f+n_f$ are
  equivalent with respect to \FPT-reductions, and so are $n_f$ and $n_f+m_f$
  for $\BLP{\SF}{}$.
\end{remark}

Besides the natural and the standard form, we consider the natural form with
nonnegative follower variables, i.e., the follower's feasible set
\[
  \Yfeas^{\NFp}(x)\coloneqq\{y\in\R^{n_f}\mid A_fx+B_fy\le b_f,\ y\ge 0\},
\]
where, as in the standard form, the nonnegativity constraints are not counted
in~$m_f$. This is the form in which the results
of~\cite{ketkov2025notecomplexitybilevellinear} are stated. We define
$\BLP{\NFp}{\opt}$ and $\BLP{\NFp}{\pes}$ as in Definition~\ref{def:blp}.

\begin{table}[t]
  \caption{Transformations between the forms of the follower's problem
    (Lemma~\ref{lem:transform}). The columns give the follower dimensions and
    the rank of the follower's constraint matrix of the transformed instance
    in terms of those of the original instance.}
  \label{tab:transformations}
  \centering
  \begin{tabular}{@{}l@{\hspace{1em}}l@{\hspace{1em}}ccc@{}}
    \toprule
    Transformation & Construction & $n_f'$ & $m_f'$ & $\rank(B_f')$\\
    \midrule
    $\SF\to\NF$   & equations as two inequalities; $-y\le 0$ as constraints & $n_f$       & $2m_f+n_f$ & $n_f$\\
    $\NF\to\SF$   & $y=y^+-y^-$; slack variables                             & $2n_f+m_f$  & $m_f$      & $m_f$\\
    $\NFp\to\NF$  & $-y\le 0$ as constraints                                 & $n_f$       & $m_f+n_f$  & $n_f$\\
    $\NF\to\NFp$  & $y=y^+-y^-$                                              & $2n_f$      & $m_f$      & $\rank(B_f)$\\
    $\SF\to\NFp$  & equations as two inequalities                            & $n_f$       & $2m_f$     & $\rank(B_f)$\\
    $\NFp\to\SF$  & slack variables                                          & $n_f+m_f$   & $m_f$      & $m_f$\\
    \bottomrule
  \end{tabular}
\end{table}

\begin{lemma}\label{lem:transform}
  Let $F\to F'$ be one of the transformations in
  Table~\ref{tab:transformations}. Every instance of~$\BLP{}{}$ with a
  \mbox{follower's} problem in form~$F$ can be transformed in polynomial time into an
  equivalent instance of~$\BLP{}{}$ in the same scenario with a follower's
  problem in form~$F'$, with the same leader variables, leader
  \mbox{constraints}, and number~$m_c$ of coupling constraints, whose follower
  dimensions and $\rank(B_f')$ are as given in
  Table~\ref{tab:transformations}.
\end{lemma}

\begin{proof}
  The initial and transformed lower-level problems are clearly equivalent, as these are all standard transformations for LPs.
  Moreover, the old and new lower-level solutions can all be mapped to solutions of the new and old problems, respectively (by abolishing slack variables, splitting variables into positive and negative parts, or subtracting negative from positive part).
  For the transformations where free variables are split into positive and negative part, we additionally transform the upper-level parameters~$d_\ell$ and~$B_c$ into two copies with alternating signs, i.e., into~$(d_\ell,-d_\ell)$ and~$(B_c,-B_c)$, such that the new lower-level solutions have the same value with respect to the upper-level objective and coupling constraints as their mappings to solutions of the old problem.
  Thus, the upper-level problems are also equivalent.
  The follower's constraint matrices of the new instances are
  \[\begin{psmallmatrix}B_f\\-B_f\\-I\end{psmallmatrix},\quad
  (B_f\ \,{-B_f}\ \,I),\quad
  \begin{psmallmatrix}B_f\\-I\end{psmallmatrix},\quad
  (B_f\ \,{-B_f}),\quad
  \begin{psmallmatrix}B_f\\-B_f\end{psmallmatrix},\quad\text{and}\quad
  (B_f\ \,I),\]
  respectively, which yields the dimensions and ranks in
  Table~\ref{tab:transformations}.
\end{proof}

%% =====================================================================
%% Section 3: Lower level in natural form
%% =====================================================================
\section{Lower level in natural form}\label{sec:nf}

In this section, the follower's feasible set is given in natural form, i.e.,~$\Yfeas(x)=\Yfeas^{\NF}(x)$, see~\eqref{eq:Y-NF}.
We consider the number~$m_f$ of follower constraints
(Section~\ref{subsec:nf-mf}), the number~$n_f$ of follower variables
(Section~\ref{subsec:nf-nf}), and the dual dimension $m_f-\rank(B_f)$
(Section~\ref{subsec:nf-excess}) as parameters.

%% ---------------------------------------------------------------------
\subsection{The number of follower constraints}\label{subsec:nf-mf}
%% ---------------------------------------------------------------------

By Lemma~\ref{lem:nf-normal} and Remark~\ref{rem:normal-params}, we may assume
$n_f\le m_f$ when studying the parameter~$m_f$. The follower's problem is then
a linear program with exactly $m_f$ constraints and at most $m_f$ variables, and
its optimal face is induced by a subset of the $m_f$ follower constraints.
Enumerating these subsets is the basis of both results in this subsection.

In the optimistic scenario, positive results for fixed values of $n_f$ and~$m_f$ can also be inferred using an idea from the proof of~\cite[Theorem~1]{Buchheim2023BilevelInNP}, which shows membership in~$\NP$ by means of an optimal basis of the follower's problem.
In its proof, optimality of the follower is expressed by complementary slackness with respect to the certificate basis; the same formulation of bilevel optimality is used in~\cite{BuchheimDuer2025inverse} for generalized inverse linear programs.
However, in~\cite{Buchheim2023BilevelInNP}, the bilevel linear problem is given in standard form so we need to adjust the idea to our natural-form lower level.

\begin{theorem}\label{th:nf-opt-m-fpt}
  In the optimistic scenario, bilevel linear optimization with a lower level
  in natural form is \FPT{} with respect to the number~$m_f$ of follower
  constraints.
\end{theorem}

\begin{proof}
  Let $\theta\in\Q$ be given.
  For every feasible solution $(x,y)$, 
  the optimal face of the follower's problem is defined by a subset of the follower constraints.
  We thus enumerate all $2^{m_f}$ subsets~$\mathcal A\subseteq[m_f]$ and check whether the linear system
  \begin{align}\label{eq:nf-opt-mf-lp}
    \begin{array}{ll}
      c_\ell^\top x+d_\ell^\top y\le\theta\\
      \multicolumn{2}{l}{A_\ell x\le b_\ell,\ 
      A_cx+B_cy\le b_c,\ 
      A_fx+B_fy\le b_f}\\
      B_f^\top\lambda=d_f,\ \lambda\leq 0 \\
      (A_fx+B_fy)_i=(b_f)_i\quad&\text{for all } i\in\mathcal A \\
      \lambda_i = 0\quad &\text{for all } i\not\in\mathcal A
    \end{array}
  \end{align}
  in the variables $(x,y,\lambda)$ is feasible. The instance is a yes-instance if and
  only if this is the case for some~$\mathcal A$.

  Indeed, for every solution $(x,y)$ of~\eqref{eq:nf-opt-mf-lp},~$(x,y)$ is a feasible
  solution of~$\BLP{\NF}{\opt}$ with objective value at most~$\theta$:
  We derive~$y\in\Yfeas(x)$, and the multiplier $\lambda$
  is a feasible solution of the dual problem
  ${\max\{\lambda^\top(b_f-A_fx)\mid B_f^\top\lambda=d_f,\ \lambda\le 0\}}$ of
  the follower's problem that satisfies complementary slackness with~$y$, so
  that $y\in\Psiopt(x)$. Conversely, if $(x,y)$ is a feasible solution with
  objective value at most~$\theta$, then the
  follower's dual has an optimal solution~$\lambda$, and by complementary
  slackness, $y$ satisfies all constraints in the support $\mathcal
  A\coloneqq\{i\mid\lambda_i\neq 0\}$ with equality; hence $(x,y,\lambda)$ is a
  solution of~\eqref{eq:nf-opt-mf-lp} for this~$\mathcal A$. The algorithm
  solves at most $2\cdot 2^{m_f}$ linear feasibility problems of polynomial
  size,
  which yields an $\FPT$-algorithm with respect to~$m_f$.
\end{proof}

In the pessimistic scenario, Ketkov and Prokopyev~\cite{ketkov2025notecomplexitybilevellinear} showed that the problem can be solved efficiently for every fixed~$m_f$ if the lower level is given in natural form with nonnegative variables.
Their algorithm enumerates candidate bases of the follower's optimal face and the cells of a hyperplane arrangement in a space of dimension~$m_f+1$.
While their proof only yields an~$\XP$-algorithm, in our case of a natural form lower-level, all these quantities can be bounded by functions
of~$m_f$ alone, using Lemma~\ref{lem:nf-normal}, which yields fixed-parameter tractability.
The following proof follows the proof in~\cite{ketkov2025notecomplexitybilevellinear} almost completely.
We adapt it to natural form without nonnegativity constraints on the variables, remove the assumption that the feasible sets of leader and follower are nonempty and bounded, and bound all quantities in terms of~$m_f$.

\begin{theorem}\label{th:nf-pes-m-fpt}
  In the pessimistic scenario, bilevel linear optimization with a lower level
  in natural form is \FPT{} with respect to the number~$m_f$ of follower
  constraints.
\end{theorem}

\begin{proof}
We consider the decision version of~$\BLP{\NF}{\pes}$ and move the
  leader's objective function to the coupling constraints as in
  Remark~\ref{rem:reformulations}(c).
  By Lemma~\ref{lem:nf-normal}, we may
  assume $\rank(B_f)=n_f\le m_f$ without changing~$m_f$.
  Now for a given leader decision~$x$, we consider the dual problem
  \begin{equation} \label{eq:nf-pess-m-dual}
    \max_\lambda\,\{(A_fx-b_f)^\top\lambda\mid B_f^\top\lambda=-d_f,\ \lambda\ge 0\}.
  \end{equation}
  Its feasible region does not depend on~$x$, and the number~$N$ of its basic
  feasible solutions $\bar\lambda_1,\dots,\bar\lambda_N$ is bounded
  by~$\binom{m_f}{n_f}\le 2^{m_f}$.
  We can thus enumerate all such bases in advance
  and, if we additionally ensure primal feasibility, the dual optimum is taken in one of the bases.
  We introduce an auxiliary variable~$t\in\R$ to model the dual optimal value.
  By substituting~$w\coloneqq b_f-A_fx\in\R^{m_f}$,
  \begin{equation*}
      t \geq -w^\top\bar\lambda_i\qquad \text{for all } i\in[N]
  \end{equation*}
  ensures that~$t\in\R$ is bounded from below by the dual optimal value.
  If~$t$ additionally satisfies~$t\leq -w^\top\bar\lambda_i$ for some~$i\in[N]$, it is equal to the dual optimal value.
  If $N=0$, the dual problem is
  infeasible, so that the follower's problem never has an optimal solution and
  no feasible solution exists.
  Assuming for now that~$t$ takes the exact dual optimal value, the set of optimal follower solutions can be written as
  \[
    P_{w,t}\coloneqq\{y\in\R^{n_f}\mid B_fy\leq w,\ d_f^\top y=t\}.
  \]
  So while the leader's dimension~$n_\ell$ can be arbitrarily large, the leader's decision influences~$P_{w,t}$ only through the~$m_f+1$ entries~$(w,t)$.
  Hence, the coupling constraints are satisfied if and only if
  \[
    \max_{y\in P_{w,t}}\,(B_c)_{(j)}y\le(b_c)_j-(A_c)_{(j)}x\quad\text{for all } j\in [m_c+1].
  \]
  Each of these maxima is bounded from above if the corresponding dual
  program is feasible, i.e., if the polyhedron
  \[
    \mathit{DP}_j\coloneqq\big\{(\alpha,\beta)\in\R^{m_f}_+\times\R\ |\ (B_f^\top,d_f)\begin{psmallmatrix}\alpha\\\beta\end{psmallmatrix}=(B_c)_{(j)}^\top\big\}
  \]
  is nonempty. This condition is independent of~$(x,w,t)$ and can be checked
  efficiently in advance. If it fails for some~$j$, the maximum is unbounded
  whenever $P_{w,t}\neq\emptyset$, so that no feasible solution exists; hence we
  may assume that all maxima are bounded. Since $\rank(B_f)=n_f$, the
  polyhedron~$P_{w,t}$ contains no line, so that it has an extreme point whenever
  it is nonempty, and each maximum is attained at an extreme point of~$P_{w,t}$.
  The extreme points of~$P_{w,t}$ are defined by $n_f$ linearly independent active
  constraints, which can be chosen to include the constraint $d_f^\top
  y=t$ and~$n_f-1$ of the~$m_f$ inequality constraints.
  We may assume~$d_f\neq 0$ without loss of generality, otherwise an extreme point is defined by one more inequality constraint instead and all the arguments follow by analogy.
  For such an index set $\mathcal B\subseteq[m_f]$ with~$|\mathcal B|=n_f-1$,
  the extreme point is $\bar y=M_{\mathcal B}^{-1}r_{\mathcal B}(w,t)$, where
  \[
    M_{\mathcal B}\coloneqq\begin{smatrix}d_f^\top\\(B_f)_{(\mathcal B)}\end{smatrix}
    \quad\text{and}\quad
    r_{\mathcal B}(w,t)\coloneqq\begin{smatrix}t\\w_{\mathcal B}\end{smatrix};
  \]
  note that $M_{\mathcal B}$ is nonsingular by the linear independence of the
  constraints. Thus, the set of candidate (sub-)bases of extreme points
  of~$P_{w,t}$ is
  \[
    \mathfrak B\coloneqq\big\{\mathcal B\subseteq[m_f]\ \big|\ |\mathcal B|=n_f-1,\ \det(M_{\mathcal B})\neq 0\big\},
    \qquad
    |\mathfrak B|\le\textstyle\binom{m_f}{n_f-1}\le 2^{m_f}.
  \]
  A candidate basis $\mathcal B\in\mathfrak B$ is feasible for~$(w,t)$ if and only
  if the resulting basic solution satisfies the remaining constraints in~$\mathcal N\coloneqq[m_f]\setminus\mathcal B$, i.e., if
  \begin{equation}\label{eq:basis-feas}
    (B_f)_{(\mathcal N)}M_{\mathcal B}^{-1}r_{\mathcal B}(w,t)\le w_{\mathcal N}.
  \end{equation}
  For every $\mathcal B\in\mathfrak B$, the set
  $W_{\mathcal B}\coloneqq\{(w,t)\in\R^{m_f}\times\R\mid\text{\eqref{eq:basis-feas} holds}\}$
  is a polyhedron, and the coupling constraints are satisfied if and only if
  \[
    \max_{\mathcal B\in\mathfrak B:\,(w,t)\in W_{\mathcal B}}(B_c)_{(j)}M_{\mathcal B}^{-1}r_{\mathcal B}(w,t)\le(b_c)_j-(A_c)_{(j)}x\quad\text{for all } j\in[m_c+1].
  \]
  Each set $W_{\mathcal B}$ is defined by $m_f-(n_f-1)$ linear inequalities in~$\R^{m_f+1}$.
  Combining these inequalities for all~$\mathcal B\in\mathfrak B$ together with the inequalities~$t\leq -w^\top\bar\lambda_i$ for all~$i\in[N]$ yields an arrangement of at most
  \[
    p\coloneqq(m_f-n_f+1)\,|\mathfrak B|+N\le m_f\textstyle\binom{m_f}{n_f-1}+2^{m_f}\le (m_f+1)2^{m_f}\le 2^{m_f^2+1}
  \]
  hyperplanes in the space~$\R^{m_f+1}$. This arrangement partitions~$\R^{m_f+1}$ into~$\tilde p\le (2p+1)^{m_f+1}$ relatively open 
  polyhedral cells~$C_1,\dots,C_{\tilde p}$,
  see~\cite{zaslavsky1975facing}.
  With the incremental construction method of
  Edelsbrunner, O'Rourke, and
  Seidel~\cite{edelsbrunner1986arrangementsOfLines}, the cells can be
  constructed explicitly in~$O(\tilde p)$ time and space.
  On each cell~$C_g$,~$g\in[\tilde p]$, each of these inequalities is
  strictly violated, strictly satisfied, or tight.
  We only consider the cells where at least one of the inequalities~$t\leq -w^\top\bar\lambda_i$ is satisfied, i.e., where~$t$ actually takes the dual optimal value of~\eqref{eq:nf-pess-m-dual}.
  Moreover, on each such cell~$C_g$, the status of the inequalities~\eqref{eq:basis-feas} yields a fixed subcollection~$\mathfrak B_g\subseteq\mathfrak B$ of bases that are feasible for~$P_{w,t}$ on the entire cell.
  The primal problem is feasible as soon as one of the bases in~$\mathfrak B$ is feasible, so that we can restrict ourselves to the cells~$C_g$ with~$\mathfrak B_g\neq\emptyset$.
  For $(w,t)\in C_g$, the coupling constraints are then satisfied
  if and only if
  \[
    (B_c)_{(j)}M_{\mathcal B}^{-1}r_{\mathcal B}(w,t)\le(b_c)_j-(A_c)_{(j)}x\quad\text{for all } j\in[m_c+1],\ \mathcal B\in\mathfrak B_g.
  \]
  Since $C_g$ is relatively open, it can be written as
  \[
    C_g=\{(w,t)\in\R^{m_f}\times\R\mid E^{(g)}\begin{smatrix} w \\ t \end{smatrix}=e^{(g)},\ F^{(g)}\begin{smatrix} w \\ t \end{smatrix}<f^{(g)}\},
  \]
  where $E^{(g)}\begin{smatrix} w \\ t \end{smatrix}=e^{(g)}$ collects the hyperplanes containing~$C_g$ and
  $F^{(g)}\begin{smatrix} w \\ t \end{smatrix}<f^{(g)}$ the strict inequalities for the remaining hyperplanes.
  The strict inequalities cannot be modeled in a linear program. We therefore
  relax them to~$F^{(g)}\begin{smatrix} w \\ t \end{smatrix}+\varepsilon\mathbf 1\le f^{(g)}$ with an auxiliary
  variable $\varepsilon\in\R$, where $\mathbf 1$ denotes the all-ones vector, and
  maximize~$\varepsilon$.

  In total, the instance can be solved by enumerating all
  relatively open polyhedral cells $C_g\in\{C_1,\dots,C_{\tilde p}\}$ with~$t\leq -w^\top\bar\lambda_i$ for some~$i\in[N]$ and~$\mathfrak B_g\neq\emptyset$, and solving the resulting linear programs
\refstepcounter{equation}\label{eq:pess-m-cert}
  \begin{alignat*}{3}
    \max_{x,y,w,t,\varepsilon}\quad & \varepsilon\\
    \st~~~\quad & A_\ell x\le b_\ell,\ 
    A_fx+B_fy \leq b_f\\
    & t \geq w^\top\bar\lambda_i && \quad\text{for all } i\in [N]\\
    & E^{(g)}\begin{smatrix} w \\ t \end{smatrix}=e^{(g)},\ F^{(g)}\begin{smatrix} w \\ t \end{smatrix}+\varepsilon\mathbf 1\le f^{(g)}\\
    & w=b_f-A_fx\\
    & (B_c)_{(j)}M_{\mathcal B}^{-1}r_{\mathcal B}(w,t)\le(b_c)_j-(A_c)_{(j)}x && \quad\text{for all } j\in[m_c+1],\ \mathcal B\in\mathfrak B_g.
  \end{alignat*}  
  For fixed~$g$, there exists~$x$ satisfying the constraints above with $(w,t)\in C_g$ if and only if this linear program has a
  strictly positive optimal value or is unbounded. Hence, the instance is a
  yes-instance if and only if this holds for one of these linear programs.
  Besides computing the bases, the hyperplanes, and the cells, this requires
  solving at most
  \[2^{m_f}\cdot\tilde p=
  2^{m_f}\cdot (2^{m_f^2+2}+1)^{m_f+1}\le 2^{(m_f+2)^3}\]
  linear
  programs of polynomial size, which yields an \FPT-algorithm with respect
  to~$m_f$.
\end{proof}

%% ---------------------------------------------------------------------
\subsection{The number of follower variables}\label{subsec:nf-nf}
%% ---------------------------------------------------------------------

Fixing the number~$n_f$ of follower variables only bounds the dimension of the
follower's problem but not the number of its constraints. In the optimistic
scenario, the problem remains tractable for every fixed value of~$n_f$.

\begin{proposition}[\cite{LiuSpencer1995few,Deng1998BilevelNPhard,ketkov2025notecomplexitybilevellinear}]\label{prop:nf-opt-n-xp}
  In the optimistic scenario, bilevel linear optimization with a lower level
  in natural form is in~$\XP$ with respect to the number~$n_f$ of follower
  variables.
\end{proposition}

\begin{proof}
  The proof is similar to that of Theorem~\ref{th:nf-opt-m-fpt}: 
  Only~$n_f$ constraints are needed to define a basis of the follower's problem.
  Moreover, for every solution to~\BLP{\NF}{\opt}, there exists a primal-dual optimal basis for the follower's problem~\cite{goldman_tucker1957theory_of_lp} and the optimal set of the follower's problem is induced by the primal objective value of the basic feasible solution.
  By considering two follower variables, one basic feasible solution~$\bar y$ that defines the optimal value and one that defines the follower's reaction, it suffices to enumerate the bases~$\mathcal B\subseteq[m_f]$ with~$|\mathcal B|= n_f$, of which there are~$\binom{m_f}{n_f}\leq 2m_f^{n_f}$ many, and to check a linear system similar to~\eqref{eq:nf-opt-mf-lp}.
\end{proof}

Next we show that the exponent of~$m_f$ in the running time bound of Proposition~\ref{prop:nf-opt-n-xp} cannot be made independent of~$n_f$, unless $\FPT=\WP$.
In the proof, we use a lemma which
shows that it is possible to enforce a variable~$\xi\in[0,1]^q$ to take a binary value with exactly~$k$ many 1-values by considering additional linear constraints and the optimal value of a linear program with only~$k$ variables.

\begin{lemma}\label{lem:k-domain}
    Let~$\xi\in[0,1]^q$ be fixed and~$k\leq q$.
    Consider the linear system
    \begin{equation}\label{eq:k-domain-ul}
        \textstyle\sum_{i=1}^q \bar\xi_{si} = 1\ \text{for all}\ s\in[k],\quad \sum_{s=1}^k \bar\xi_{si} = \xi_i\ \text{for all}\ i\in[q]
    \end{equation}
    in~$\bar\xi\in[0,1]^{k\times q}$ and the~$\bar\xi$-parameterized linear program
    \begin{equation}\label{eq:k-domain-ll}
    \begin{aligned}
        \min_{y}\quad   & -\textstyle\sum_{s=1}^k y_s \\
        \st\quad        & y_s \leq 1-\bar\xi_{si}\qquad \text{for all } s\in[k],\ i\in[q].
    \end{aligned}
    \end{equation}
    Then there exists a solution~$\bar\xi$ to~\eqref{eq:k-domain-ul} such that the optimal value to~\eqref{eq:k-domain-ll} 
    is nonnegative if and only if~$\xi\in\{0,1\}^q$ with~$\sum_{i=1}^q \xi_i=k$.
\end{lemma}
\begin{proof}
    Assume that~$\bar\xi$ solves~\eqref{eq:k-domain-ul} and~$y$ solves~\eqref{eq:k-domain-ll} with objective value at most zero.
    Since the unique optimal solution to~\eqref{eq:k-domain-ll} is~$y_s=1-\max_{i\in[q]} \bar \xi_{si}\geq 0$, $s\in[k]$, the objective value is zero, and $y=0$, so that for each
    $s\in[k]$ there exists $i\in[q]$ with $\bar\xi_{si}=1$; together with
    $\sum_{i=1}^q\bar\xi_{si}=1$ and $\bar\xi\ge 0$, it follows that $\bar\xi$ is binary.
    By $\sum_{s=1}^k\bar\xi_{si}\le 1$, the vector $\xi$ is binary and contains
    exactly $k$ entries equal to~$1$.
    
    Conversely, if~$\xi\in\{0,1\}^q$ with exactly~$k$ many 1-values, let~$i_1<\dots<i_k$ be an ordering of the 1-indices of~$\xi$.
    Setting~$\bar\xi_{si_s}=1$ for all~$s\in[k]$ and~$\bar\xi_{si}=0$ else yields a feasible value for~$\bar\xi$.
\end{proof}

\begin{theorem}\label{th:nf-opt-n-wp}
  In the optimistic scenario, bilevel linear optimization with a lower level
  in natural form is $\WP$-complete with respect to the number~$n_f$ of
  follower variables, even if there are no leader or coupling constraints.
\end{theorem}

\begin{proof}
  To show membership in $\WP$, we \FPT-reduce to \kALLI. By
  Lemma~\ref{lem:nf-normal} and Remark~\ref{rem:normal-params}, we may assume
  $n_f\le m_f$. As shown in the proofs of Theorem~\ref{th:nf-opt-m-fpt} and
  Proposition~\ref{prop:nf-opt-n-xp}, an instance of the decision version
  with bound~$\theta$ is a yes-instance if and only if, for some basis~$\mathcal
  B\subseteq[m_f]$ with $|\mathcal A|=n_f$, the following linear system in
  the variables $(x,y,\bar y,\lambda)$ is feasible:
  \refstepcounter{equation}\label{eq:wp1}
  \begin{alignat}{2}
    & c_\ell^\top x+d_\ell^\top y\le\theta \tag{\theequation a}\label{eq:wp1-a}\\
    & A_\ell x\le b_\ell,\ 
    A_cx+B_cy\le b_c,\ 
    && A_fx+B_fy\le b_f \tag{\theequation b}\label{eq:wp1-b}\\
    & d_f^\top y = d_f^\top\bar y  \tag{\theequation c}\label{eq:wp1-c}\\
    & A_fx+B_f\bar y \leq b_f  \tag{\theequation d}\label{eq:wp1-d}\\
    & B_f^\top\lambda=d_f,\ \lambda\le 0 \tag{\theequation e}\label{eq:wp1-e}\\
    & (A_fx+B_f\bar y)_i=(b_f)_i && \quad\text{for all } i\in\mathcal B \tag{\theequation f}\label{eq:wp1-f}\\
    & \lambda_i=0 && \quad\text{for all } i\notin\mathcal B. \tag{\theequation g}\label{eq:wp1-g}
  \end{alignat}
  For the reduction, let $L_1$ consist of the
  inequalities~\eqref{eq:wp1-a}--\eqref{eq:wp1-e}, and define the numbered
  systems $L_2$ and~$L_3$ with index set $[m_f]$ by
  \[
    \begin{array}{@{}lll@{}}
      L_2\colon & (A_fx+B_f\bar y)_i\ge(b_f)_i,\quad &i\in [m_f],\\[0.5ex]
      L_3\colon & \lambda_i\ge 0,\quad &i\in [m_f].
    \end{array}
  \]
  By further setting $k\coloneqq n_f$, the correctness of the reduction is
  clear.

  To show $\WP$-hardness, we \FPT-reduce from \WCS, similarly to the reduction
  from \WCS to \kLI in~\cite{downey2013fundamentals}.
  Let $(C,k)$ be an instance of \WCS, where $C$ has inputs
  $X_1,\dots,X_q$ and, without loss of generality, further gates
  $g_1,\dots,g_r$ of fan-in at most two. If $k>q$, the instance is a
  no-instance, and we output a trivial no-instance; so let $k\le q$.
  We use the system $L_C(u,\omega)$ of Lemma~\ref{lem:circuit} and the idea of Lemma~\ref{lem:k-domain} and define the
  feasible set of the leader as
  \[
    \textstyle X\coloneqq\Big\{(x,\omega)\in[0,1]^{k\times q}\times[0,1]^r\ \Big|\
      \sum_{i=1}^q x_{si}=1\ \text{for all } s\in[k],\ \
      \sum_{s=1}^k x_{si}\le 1\ \text{for all } i\in[q],\ \
      L_C(u(x),\omega)\Big\},
  \]
  where $u(x)\in\R^q$ is given by $u(x)_i\coloneqq\sum_{s=1}^kx_{si}$, i.e., each
  variable~$u_i$ in~$L_C$ is replaced by $\sum_{s=1}^kx_{si}$.
  In order to model the binarity of~$x$ implicitly, we define the following lower-level program parametrized by~$x$:
  \begin{equation*}
    \begin{array}{ll}
      \min\limits_{y} & -\sum_{s=1}^ky_s\\[0.5ex]
      \,\st & y_s\le 1-x_{si}\quad\text{for all } s\in[k],\ i\in[q].
    \end{array}
  \end{equation*}
  Finally, we define the leader's objective as $\min\sum_{s=1}^ky_s$ and shift
  all constraints of~$X$ to the follower's problem, which is possible by
  Remark~\ref{rem:reformulations}(a). The resulting instance has no leader or
  coupling constraints, its follower has $k$~variables, and it can be
  constructed in polynomial time. We claim that $(C,k)$ is a yes-instance if
  and only if the decision version with $\theta=0$ is a yes-instance, i.e.,
  if there exists a feasible solution with objective value at most zero; the
  objective value of every feasible solution is nonnegative by construction.

  Assume that there exists a satisfying input $(X_1,\dots,X_q)$ for~$C$ in which
  exactly $k$ variables have value~$1$.
  Then by Lemma~\eqref{lem:circuit}, there exists~$\omega\in[0,1]^r$ such that~$L_C(u,\omega)$ is satisfied for~$u_i=X_i$.
  By Lemma~\ref{lem:k-domain}, the latter holds if and only if there exists~$(x,\omega)$ such that the optimal value of the bilevel problem is at most zero.

  Conversely, assume that there exists a feasible solution $(x,\omega,y)$
  with objective value at most zero.
  Then~$u(x)$ is binary and contains exactly~$k$-many 1-entries by Lemma~\ref{lem:k-domain}.
  Moreover,~$L_C(u(x),\omega)$ is satisfied, so, by the definition of~$X$ and Lemma~\ref{lem:circuit}, the corresponding input $(X_1,\dots,X_q)=u(x)$ satisfies the circuit~$C$.
\end{proof}

Note that~$\WP$-completeness already implies membership in~$\XP$, so regarding the complexity result, Proposition~\ref{prop:nf-opt-n-xp} becomes redundant.
However, its proof is rather simple and yields a more intuitive way of solving~$\BLP{\NF}{\opt}$ with an~$\XP$-algorithm for fixed~$n_f$.

In the pessimistic scenario, fixing the number of follower variables does not
lead to tractability. Ketkov and
Prokopyev~\cite{ketkov2025notecomplexitybilevellinear} attribute this
difference between the two scenarios to the unbounded number of coupling
constraints which impose stricter conditions in the pessimistic scenario.

\begin{proposition}[\cite{ketkov2025notecomplexitybilevellinear}]\label{prop:nf-n-pes-np}
  In the pessimistic scenario, bilevel linear optimization with a lower level
  in natural form is $\NP$-hard even if $n_f=3$ is fixed. In particular, it is
  \paraNP-hard with respect to~$n_f$.
\end{proposition}

\begin{proof}
  Bilevel linear optimization~$\BLP{\NFp}{\pes}$ is $\NP$-hard for
  $n_f=6$, i.e., in the pessimistic scenario if the upper and the lower level are given with inequality
  constraints and nonnegative
  variables~\cite[Theorem~3]{ketkov2025notecomplexitybilevellinear}.
  The proof from~\cite{ketkov2025notecomplexitybilevellinear} even requires only three lower-level variables if nonnegativity of the variables is not a necessary constraint. This proves the statement.
\end{proof}

%% ---------------------------------------------------------------------
\subsection{The dual dimension}\label{subsec:nf-excess}
%% ---------------------------------------------------------------------

Under the normalization $\rank(B_f)=n_f\le m_f$ of Lemma~\ref{lem:nf-normal},
the dual dimension is $m_f-\rank(B_f)=m_f-n_f$.
We prove that bounding this parameter renders the problem tractable, even when~$m_f$ and~$n_f$ are arbitrarily large.

\begin{theorem}\label{th:nf-opt-m-n-xp}
  In the optimistic scenario, bilevel linear optimization with a lower level
  in natural form is in~$\XP$ with respect to the dual dimension
  $m_f-\rank(B_f)$.
\end{theorem}

\begin{proof}
  Due to Lemma~\ref{lem:nf-normal}, we can assume $\rank(B_f)=n_f$, so that
  bases of the follower's problem exist; this does not change $m_f-\rank(B_f)$
  by Remark~\ref{rem:normal-params}.
  Let $\theta\in\Q$ be given. For every feasible solution~$(x,y)$, the
  follower's problem has a primal-dual optimal basis
  $\mathcal B\subseteq[m_f]$ with $|\mathcal B|=n_f$~\cite{goldman_tucker1957theory_of_lp}. Thus, the instance is
  a yes-instance if and only if, for some basis~$\mathcal B$, the linear
  system
  \begin{equation}\label{eq:nf-excess-lp}
    \begin{array}{ll}
      c_\ell^\top x+d_\ell^\top y\le\theta &\\[0.5ex]
      \multicolumn{2}{l}{A_\ell x\le b_\ell,\ 
      A_cx+B_cy\le b_c,\ 
      A_fx+B_fy\le b_f}\\
      d_f^\top y=d_f^\top\bar y &\\
      A_fx+B_f\bar y\le b_f &\\
      B_f^\top\mu=d_f,\ \mu\le 0 &\\
      (A_fx+B_f\bar y)_j=(b_f)_j & \text{for all } j\in\mathcal B\\
      \mu_j=0 & \text{for all } j\notin\mathcal B
    \end{array}
  \end{equation}
  in the variables $x$, $y$, $\bar y$, and~$\mu$ is feasible.
  For every solution of~\eqref{eq:nf-excess-lp}, the pair $(x,y)$ is a
  feasible solution with objective value at most~$\theta$, since $\bar y$ is
  an optimal follower solution by complementary slackness with~$\mu$, and $y$
  is lower-level feasible with the same objective value. Conversely, every feasible
  solution $(x,y)$ with objective value at most~$\theta$ yields a solution
  of~\eqref{eq:nf-excess-lp} for a primal-dual optimal basis~$\mathcal B$ of the
  follower's problem, its basic solution~$\bar y$, and the corresponding
  dual solution~$\mu$.
  The enumeration of the at most
  \[\textstyle\binom{m_f}{n_f}=\binom{m_f}{m_f-n_f}\le m_f^{\,m_f-\rank(B_f)}\]
  bases
  and the solution of the corresponding linear feasibility problems yield the
  result.
\end{proof}

In the pessimistic scenario, an analogous approach does not seem to be
possible, since modeling the worst-case reaction of the follower with respect
to each coupling constraint is more difficult. Nevertheless, the problem
belongs to~$\XP$ also in this scenario. The proof follows the same lines as the
proof of Theorem~\ref{th:nf-pes-m-fpt}. The main difference is that the
maximization over the follower's optimal set is dualized, so that the
decomposition into cells takes place in a space of dimension
$m_f-\rank(B_f)+1$ instead of~$m_f+1$.

\begin{theorem}\label{th:nf-pess-m-n-xp}
  In the pessimistic scenario, bilevel linear optimization with a lower level
  in natural form is in~$\XP$ with respect to the dual dimension
  $m_f-\rank(B_f)$.
\end{theorem}

\begin{proof}
  We consider the decision version of~$\BLP{\NF}{\pes}$ and move the
  leader's objective to the coupling constraints as in
  Remark~\ref{rem:reformulations}(c), which increases the number of coupling
  constraints by one to~$m_c+1$ in total. By Lemma~\ref{lem:nf-normal}, we may
  again assume $\rank(B_f)=n_f$; this does not change $m_f-\rank(B_f)$ by
  Remark~\ref{rem:normal-params}. Define $k\coloneqq m_f-n_f$.
  For a given leader decision~$x$, we consider the dual problem of the
  follower's problem, namely
  \[
    \max_\lambda\,\{(A_fx-b_f)^\top\lambda\mid B_f^\top\lambda=-d_f,\ \lambda\ge 0\}.
  \]
  This linear program is in standard form, and the number of its basic
  feasible solutions~$\bar\lambda_1,\dots,\bar\lambda_N$ is bounded
  by~$\binom{m_f}{n_f}=\binom{m_f}{k}\le m_f^k$. We can thus enumerate all bases and
  model the optimality of~${\bar\lambda\in\{\bar\lambda_1,\dots,\bar\lambda_N\}}$
  by the linear constraints
  \[
    (A_fx-b_f)^\top\bar\lambda\ge(A_fx-b_f)^\top\bar\lambda_i\quad\text{for all } i\in[N]
  \]
  if we additionally ensure primal feasibility.
  Moreover, the set of optimal follower solutions can then be written as
  \begin{equation}\label{eq:pess-m-n-primal-opt}
    P_x\coloneqq\{y\in\R^{n_f}\mid B_fy\le b_f-A_fx,\ d_f^\top y=(A_fx-b_f)^\top\bar\lambda\}.
  \end{equation}
  We may assume~$d_f\neq 0$, otherwise all terms including~$d_f$ are omitted and the arguments apply by analogy.
  Hence, the coupling constraints are satisfied if and only if
  \[
    \max_{y\in P_x}\,(B_c)_{(j)}y\le(b_c)_j-(A_c)_{(j)}x\quad\text{for all } j\in[m_c+1].
  \]
  By linear programming duality, this holds if and only if
  \begin{equation}\label{eq:pess-m-n-dual-lp}
    \min_{(\alpha,\beta)\in\mathit{DP}_j}\big\{(b_f-A_fx)^\top\alpha+\big((A_fx-b_f)^\top\bar\lambda\big)\beta\big\}\le(b_c)_j-(A_c)_{(j)}x\quad\text{for all } j\in[m_c+1]
  \end{equation}
  with
  \begin{equation*}
    \mathit{DP}_j\coloneqq\big\{(\alpha,\beta)\in\R^{m_f}_+\times\R\ |\ (B_f^\top,d_f)\begin{psmallmatrix}\alpha\\\beta\end{psmallmatrix}=(B_c)_{(j)}^\top\big\}.
  \end{equation*}
  The dual polyhedron~$\mathit{DP}_j$ does not depend on~$x$.
  If~$\mathit{DP}_j=\emptyset$ for some~$j\in[m_c+1]$, then the maximization problem in~\eqref{eq:pess-m-n-primal-opt} is infeasible or unbounded and hence~$\BLP{\NF}{\pes}$ is infeasible.
  This can be checked a priori, so we assume all~$\mathit{DP}_j$ to be nonempty.
  
  Now since
  $\rank(B_f^\top,d_f)=n_f$, the kernel of~$(B_f^\top,d_f)$ has dimension~$k+1$. 
  By its definition, the polyhedron~$\mathit{DP}_j$ is contained in the affine
  subspace~$\{v^{(j)}+U\mu\mid \mu\in\R^{k+1}\}$, where the columns of~$U$ contain a basis of~$\ker(B_f^\top,d_f)$
  and only the support vector~$v^{(j)}$ depends on the
  index~$j$ of the coupling constraint. Note that $U$ and all
  $v^{(j)}$ can be determined efficiently. 
  Moreover, for each $j\in[m_c+1]$, we can determine the representations
  $\bar\mu^{(j)}_1,\dots,\bar\mu^{(j)}_{N_j}\in\R^{k+1}$ of all basic feasible
  solutions of~$\mathit{DP}_j$ with respect to~$U$, where~$N_j\le\binom{m_f+1}{k+1}$, in polynomial time for fixed~$k$.
  By substituting
  \begin{equation*}
    w\coloneqq U^\top\begin{smatrix}b_f-A_fx\\(A_fx-b_f)^\top\bar\lambda\end{smatrix}\in\R^{k+1}
    \quad\text{and}\quad
    t_j\coloneqq\begin{smatrix}b_f-A_fx\\(A_fx-b_f)^\top\bar\lambda\end{smatrix}^\top v^{(j)}\in\R,
  \end{equation*}
  the objective value of a basic feasible solution~$\bar\mu^{(j)}$
  in~\eqref{eq:pess-m-n-dual-lp} equals $t_j+w^\top\bar\mu^{(j)}$, and the
  optimality of~$\bar\mu^{(j)}$ for~\eqref{eq:pess-m-n-dual-lp} is equivalent to
  \[
    w^\top\bar\mu^{(j)}\le w^\top\bar\mu^{(j)}_i\quad\text{for all } i\in[N_j].
  \]
  Note that the minimum is attained at an extreme point, since we require the
  primal feasible region~$P_x$ to be nonempty by the choice of~$\bar\lambda$
  and~$x$.

  Combining all inequalities of the type $w^\top\bar\mu^{(j)}_i\le
  w^\top\bar\mu^{(j)}_h$ for all $j\in[m_c+1]$ and $i,h\in[N_j]$ with~${i<h}$
  yields an arrangement of at most
  $p\coloneqq\sum_{j=1}^{m_c+1}N_j^2\le(m_c+1)(m_f+1)^{2k+2}$
  hyperplanes in~$\R^{k+1}$.
  With a similar argument as in the proof of
  Theorem~\ref{th:nf-pes-m-fpt}, this arrangement induces~$\tilde
  p\le (2p+1)^{k+1}$
  relatively open polyhedral
  cells that partition the space~$\R^{k+1}$,
  see~\cite{zaslavsky1975facing}.
  With the incremental construction method of Edelsbrunner, O'Rourke, and Seidel~\cite{edelsbrunner1986arrangementsOfLines}, the cells can be
  constructed explicitly in $O(\tilde p)$ time and space.
  By taking closures and keeping only inclusion-maximal sets, we obtain a collection of closed sets~$C_1,\dots,C_q$ with~${q\le\tilde p}$ that cover~$\R^{k+1}$, such that, for each $j\in[m_c+1]$,
  the same basic feasible solution~$\bar\mu^{(j,g)}$ is optimal
  for~\eqref{eq:pess-m-n-dual-lp} on~$C_g$.

  In total, the instance can be solved by enumerating all dual basic feasible
  solutions $\bar\lambda\in\{\bar\lambda_1,\dots,\bar\lambda_N\}$ and all
  sets~$C_g\in\{C_1,\dots,C_q\}$, and
  checking whether one of the resulting linear systems
  \begin{equation}\label{eq:pess-m-n-cert}
    \begin{array}{ll}
    A_\ell x\le b_\ell,\ 
    A_fx+B_fy\le b_f\\
    (A_fx-b_f)^\top\bar\lambda\ge(A_fx-b_f)^\top\bar\lambda_i & \quad\text{for all } i\in[N]\\
    w\in C_g\\
    w=U^\top\begin{smatrix}b_f-A_fx\\(A_fx-b_f)^\top\bar\lambda\end{smatrix} \\
    t_j=\begin{smatrix}b_f-A_fx\\(A_fx-b_f)^\top\bar\lambda\end{smatrix}^\top v^{(j)} & \quad\text{for all } j\in[m_c+1]\\
    w^\top\bar\mu^{(j,g)}\le(b_c)_j-(A_c)_{(j)}x-t_j & \quad\text{for all } j\in[m_c+1] 
    \end{array}
  \end{equation}
  in the variables $x$, $y$, $w$, and~$t$ is feasible.
  Since there are at most~$Nq \le (m_c+1)^{k+1}(m_f+1)^{2(k+1)(k+2)}$ such pairs~$(\bar\lambda,C_g)$, and each linear system~\eqref{eq:pess-m-n-cert} is of polynomial size, this yields an~$\XP$-algorithm.
\end{proof}

The dual dimension does not lead to fixed-parameter tractability, which
follows from the corresponding result for the standard form in
Section~\ref{sec:sf}. Although this is a forward reference, the argument is
not circular: the $\WP$-hardness part of Theorem~\ref{th:sf-m-wp} relies only 
on Section~\ref{sec:prelim}, Appendix~\ref{app:aux}, and
Lemma~\ref{lem:domain}, but not on any result of the present section.

\begin{corollary}\label{cor:nf-m-n}
  In both the optimistic and the pessimistic scenario, bilevel linear
  optimization with a lower level in natural form is $\WP$-hard with respect
  to the dual dimension $m_f-\rank(B_f)$.
\end{corollary}

\begin{proof}
  By Lemma~\ref{lem:transform} (transformation $\SF\to\NF$), every instance
  with a lower level in standard form can be transformed in polynomial time
  into an equivalent instance with a lower level in natural form in the same
  scenario, with $m_f'-\rank(B_f')=(2m_f+n_f)-n_f=2m_f$ by
  Table~\ref{tab:transformations}. This is an \FPT-reduction from bilevel
  linear optimization in standard form with parameter~$m_f$ to bilevel linear
  optimization in natural form with parameter $m_f-\rank(B_f)$, in both
  scenarios. The statement thus follows from Theorem~\ref{th:sf-m-wp}.
\end{proof}

%% =====================================================================
%% Section 4: Lower level in standard form
%% =====================================================================
\section{Lower level in standard form}\label{sec:sf}

In this section, the follower's feasible set is given in standard form, i.e.,~$\Yfeas(x)=\Yfeas^{\SF}(x)$, see~\eqref{eq:Y-SF}. 
As parameters, we consider the number~$m_f$ of follower constraints (Section~\ref{subsec:sf-mf}), the
number~$n_f$ of follower variables (Section~\ref{subsec:sf-nf}), and the
dimension $n_f-\rank(B_f)$ (Section~\ref{subsec:sf-excess}).
By Lemma~\ref{lem:sf-normal}, we may assume~${\rank(B_f)=m_f\le n_f}$. In contrast to the natural form, the bases of the
follower's problem are now subsets of the $n_f$ variables of size~$m_f$, and
the roles of the three parameters are permuted.

%% ---------------------------------------------------------------------
\subsection{The number of follower constraints}\label{subsec:sf-mf}
%% ---------------------------------------------------------------------

For a fixed number~$m_f$ of follower constraints, the problem can be solved in
polynomial time.
This follows by a transformation of the lower level into natural form.

\begin{proposition}\label{prop:sf-m-xp}
  In both the optimistic and the pessimistic scenario, bilevel linear
  optimization with a lower level in standard form is in~$\XP$ with respect
  to the number~$m_f$ of follower constraints.
\end{proposition}

\begin{proof}
  In both scenarios, bilevel linear optimization with a lower-level in natural form is in~$\XP$ with respect
  to the parameter~$m_f-\rank(B_f)$, see Theorems~\ref{th:nf-opt-m-n-xp} and~\ref{th:nf-pess-m-n-xp}.
  Further, a bilevel linear problem with a lower level in standard form can
  be transformed into an equivalent problem in natural form (Lemma~\ref{lem:transform},
  $\SF\to\NF$).
  Since the new dual dimension~$m_f'-\rank(B_f')= 2m_f$ is bounded in the initial number of constraints~$m_f$, membership in~$\XP$ follows.
\end{proof}

The results of Proposition~\ref{prop:sf-m-xp} can also be inferred from the results of Ketkov and
Prokopyev~\cite{ketkov2025notecomplexitybilevellinear} for the natural form
with nonnegative variables by an appropriate transformation of a standard form lower level into a natural form lower level with nonnegative variables (see Lemma~\ref{lem:transform},
$\SF\to\NFp$).

The next question is thus whether the dependence on~$m_f$ can be moved out of the
exponent. We show that this is not the case unless $\FPT=\WP$. Our reduction
is based on a follower's problem in standard form with only two constraints
that forces a leader variable into a prescribed finite set of rational numbers; in
the bilevel problem, this restriction is enforced by a single coupling
constraint.

\begin{lemma}\label{lem:domain}
  Let $D=\{q_1,\dots,q_r\}\subseteq\Q$ with~$q_i$, $i\in[r]$, strictly increasing.
  Let~$\bar D=D\cup \{\bar q_1,\dots,\bar q_{r-1}\}$ with~$\bar q_i\in\Q\cap (q_i,q_{i+1})$ for all~$i\in[r-1]$.
  For $\xi\in\R$, consider the linear program
  \begin{equation}\label{eq:domain-lp}
    \begin{array}{ll}
      \min\limits_{y} & \sum_{q\in\bar D}q^2y_q\\[0.5ex]
      \,\textnormal{\st} & \sum_{q\in\bar D}qy_q=\xi\\
          & \sum_{q\in\bar D}y_q=1\\
          & y_q\ge 0\quad\text{for all } q\in\bar D.
    \end{array}
  \end{equation}
  Then \eqref{eq:domain-lp} is feasible if and only if $\xi\in\conv(D)$. In
  this case, it has a unique optimal solution $y(\xi)$, and the latter satisfies
  $\sum_{q\in\bar D\setminus D}y(\xi)_q=0$ if and only if $\xi\in D$; then $y(\xi)_\xi=1$ and $y(\xi)_q=0$ for all~$q\in\bar D\setminus\{\xi\}$.
\end{lemma}

\begin{proof}
  The feasible set of~\eqref{eq:domain-lp} corresponds to all possible ways to
  write~$\xi$ as a convex combination of numbers in~$\bar D$, so that it is
  nonempty if and only if $\xi\in\conv(\bar D)=\conv(D)$. So assume $\xi\in\conv(D)$,
  and let $\xi^-\coloneqq\max\{q\in\bar D\mid q\le\xi\}$ and
  $\xi^+\coloneqq\min\{q\in\bar D\mid q\ge\xi\}$. By strict convexity of the
  square function, the optimal combination of~$\xi$ only uses~$y_q$ with
  $q\in\{\xi^-,\xi^+\}$, and it is unique.
  More precisely, let $g$ denote the piecewise linear function that
  interpolates $q\mapsto q^2$ on~$\bar D$. Since $g$ is convex with a
  breakpoint at every element of~$\bar D$, every feasible~$y$ satisfies
  $\sum_qq^2y_q=\sum_qg(q)y_q\ge g(\xi)$, with equality if and only if~$y$ is
  supported on $\{\xi^-,\xi^+\}$, and there is exactly one convex combination of $\xi^-$
  and~$\xi^+$ with mean~$\xi$. In particular, if $\xi\in\bar D$, then $\xi^-=\xi^+=\xi$ and
  $y(\xi)_\xi=1$, so that $\sum_{q\in\bar D\setminus D}y(\xi)_q=0$ if and only
  if~$\xi\in D$. Otherwise, $\xi^-$ and~$\xi^+$ are consecutive elements of~$\bar D$, so
  that one of them belongs to~$\bar D\setminus D$;
  since both~$y(\xi)_{\xi^-}$ and~$y(\xi)_{\xi^+}$ are positive, we obtain
  $\sum_{q\in\bar D\setminus D}y(\xi)_q> 0$.
\end{proof}

Several copies of~\eqref{eq:domain-lp} with pairwise disjoint sets of variables
can be combined into a single follower's problem in standard form by adding
their objective functions. The optimal set of the combined problem is the
Cartesian product of the individual optimal sets, so that, by
Lemma~\ref{lem:domain}, the follower has a unique optimal solution for every
leader decision for which the problem is feasible.
In particular, the optimistic and the pessimistic scenario coincide for the
bilevel problems constructed below.

\begin{theorem}\label{th:sf-m-wp}
  In both the optimistic and the pessimistic scenario, bilevel linear
  optimization with a lower level in standard form is $\WP$-hard with
  respect to the number~$m_f$ of follower constraints. Moreover, in the optimistic
  scenario, it is $\WP$-complete.
\end{theorem}

\begin{proof}
  We first show membership in $\WP$ in the optimistic scenario. By
  Lemma~\ref{lem:sf-normal} and Remark~\ref{rem:normal-params}, we may assume that
  $\rank(B_f)=m_f$ without increasing~$m_f$, so that every basis of the
  follower's problem consists of exactly $m_f$ variables.
  Let $\theta\in\Q$ be given.
  Membership can then be shown
  analogously to the proof of Theorem~\ref{th:nf-opt-n-wp} by an
  \FPT-reduction to \kALLI, with $L_1$ consisting of the constraints
  \begin{align*}
    &c_\ell^\top x+d_\ell^\top y\le\theta \\
    &A_\ell x\le b_\ell,\ A_cx+B_cy\le b_c,\ A_fx+B_fy=b_f,\ y\ge 0 \\
    & d_f^\top y = d_f^\top\bar y \\
    & A_fx+B_f\bar y = b_f,\ \bar y\geq 0 \\
    &B_f^\top\mu\le d_f
  \end{align*}
  and the numbered systems $L_2$ and~$L_3$ of lengths $n_f$ defined by
  \begin{alignat*}{2}
      L_2\colon\quad & (B_f^\top\mu)_i \geq (d_f)_i, && \quad i\in[n_f] \\
      L_3\colon\quad & \bar y_i\leq 0,&& \quad i\in[n_f]
  \end{alignat*}
  and $k\coloneqq m_f$.
  The variable~$\bar y$ is a lower-level optimal basic solution to define the optimal value of the lower level.
  This concludes the proof of $\WP$-membership in the optimistic scenario.

  To prove $\WP$-hardness in both scenarios,
  we reduce from \WCS. Let $X=(C,k)$ be an instance of \WCS with
  input size~$|X|$. There exist a computable function~$h$ and an
  \FPT-reduction that transforms $(C,k)$ into a Boolean circuit~$C_X$ with~${h(k)\cdot\lfloor\log|X|\rfloor}$ inputs that is satisfiable (by an
  assignment of arbitrary weight) if and only if $(C,k)$ is a
  yes-instance, see~\cite{abrahamson1995wp} or~\cite[Lemma~3.11]{flum2006parameterized}.
  We set $k'\coloneqq h(k)$ and $\ell\coloneqq\lfloor\log|X|\rfloor$, so that
  $2^\ell\le|X|$.
  By Lemma~\ref{lem:circuit}, there is a system $L_X(u,\omega)$ of linear
  inequalities of polynomial size in variables $u\in\R^{k'\ell}$ and~$\omega\in\R^r$ such that, for every binary input~$u$, the system
  $L_X(u,\cdot)$ is feasible if and only if~$u$ satisfies~$C_X$. Hence, $(C,k)$
  is a yes-instance if and only if the system
  \begin{equation}\label{eq:ls-wp-mf}
    u\in\{0,1\}^{k'\ell},\qquad \omega\in[0,1]^r,\qquad L_X(u,\omega)
  \end{equation}
  is feasible.
  We renumber the variables~$u$ as~$u_{ij}$ for $i\in[k']$ and $j\in[\ell]$.
  Then each block $u_{i\cdot}$ is an~$\ell$-dimensional binary vector, i.e.,
  the binary encoding of a number in $\{0,\dots,2^\ell-1\}$.

  We construct a bilevel linear problem in the following way. The leader controls $u$,
  $\omega$, and additional variables~${z_i\in[0,2^\ell-1]}$ with~$i\in[k']$, and has
  the leader constraints $L_X(u,\omega)$, $0\le u\le 1$, and ${0\le\omega\le
  1}$. For each~$i\in[k']$, the follower solves a copy of~\eqref{eq:domain-lp}
  with $D\coloneqq\{0,\dots,2^\ell-1\}$ and $\xi\coloneqq z_i$, in variables~$y^{(i)}_s$ and $s\in\bar D$ with~$\bar D\coloneqq D\cup \{1/2,3/2,\dots, 2^\ell-3/2\}$; these $k'$ problems are combined into a single
  follower's problem in standard form as described above. This forces each
  variable~$z_i$ to take an integer value in~${\{0,\dots,2^\ell-1\}}$ by means of the
  coupling constraints
  \begin{equation}\label{eq:wp-mf-c1}
    \sum_{s\in\bar D\setminus D}y^{(i)}_s=0\qquad\text{for all } i\in[k'].
  \end{equation}
  It remains to transfer the binary representation of~$z_i$ to the variables $u_{i\cdot}$, i.e., to ensure
  $z_i=\sum_{j=1}^\ell u_{ij}2^{j-1}$. For this, we define for each
  $j\in[\ell]$ the set
  \[
    S_j\coloneqq\{s\in\N\mid s\bmod 2^j\in\{2^{j-1},2^{j-1}+1,\dots,2^j-1\}\}
  \]
  of numbers whose $j$-th binary digit is one, and include the coupling
  constraints
  \begin{equation}\label{eq:wp-mf-c2}
    u_{ij}=\sum_{s\in\bar D\cap S_j}y^{(i)}_s\qquad\text{for all } i\in[k'],\ j\in[\ell],
  \end{equation}
  which force $u_{i\cdot}$ to take the binary representation of~$z_i$. The
  leader's objective is zero, and we consider the decision version with
  $\theta=0$, which asks whether a feasible solution exists.

  The follower's problem has $m_f=2k'=2h(k)$ constraints, so that the new
  parameter depends on~$k$ only. Since $|\bar D|=2^{\ell+1}-1\le 2|X|$, the
  construction takes \FPT-time. By Lemma~\ref{lem:domain}, for every leader
  decision with $z\in[0,2^\ell-1]^{k'}$, the follower has a unique optimal
  solution, so that the optimistic and the pessimistic scenario coincide.
  If $(C,k)$ is a yes-instance, let $u$ be a binary solution
  of~\eqref{eq:ls-wp-mf} with corresponding~$\omega$, and set
  $z_i\coloneqq\sum_{j=1}^\ell u_{ij}2^{j-1}\in D$. By Lemma~\ref{lem:domain},
  the follower's unique optimal solution is $y^{(i)}_{z_i}=1$ and
  $y^{(i)}_s=0$ for $s\neq z_i$, so that~\eqref{eq:wp-mf-c1} holds,
  and~\eqref{eq:wp-mf-c2} holds since $u_{ij}$ is the $j$-th binary digit
  of~$z_i$. Hence, a feasible solution exists. Conversely, let a feasible
  solution be given. By~\eqref{eq:wp-mf-c1} and
  Lemma~\ref{lem:domain}, every $z_i$ belongs to~$D$ and $y^{(i)}$ is the
  corresponding unit vector, so that, by~\eqref{eq:wp-mf-c2}, $u$ is binary
  and $u_{i\cdot}$ is the binary representation of~$z_i$. Since
  $L_X(u,\omega)$ holds, $u$ satisfies~$C_X$ by Lemma~\ref{lem:circuit}, and
  $(C,k)$ is a yes-instance.
\end{proof}

%% ---------------------------------------------------------------------
\subsection{The number of follower variables}\label{subsec:sf-nf}
%% ---------------------------------------------------------------------

The following result is directly obtained from Theorems~\ref{th:nf-opt-m-fpt}
and~\ref{th:nf-pes-m-fpt} by transforming the follower's problem into natural
form.

\begin{theorem}\label{th:sf-n-fpt}
  In both the optimistic and the pessimistic scenario, bilevel linear
  optimization with a lower level in standard form is \FPT{} with respect to
  the number~$n_f$ of follower variables.
\end{theorem}

\begin{proof}
  Due to Lemma~\ref{lem:sf-normal}, we can assume that $m_f\le n_f$; this
  does not change~$n_f$ by Remark~\ref{rem:normal-params}. By
  Lemma~\ref{lem:transform} (transformation $\SF\to\NF$), the instance can be
  transformed in polynomial time into an equivalent instance in the same scenario with a lower level in natural form, with $m_f'=2m_f+n_f\le 3n_f$ follower constraints by Table~\ref{tab:transformations}.
  The statement thus follows from Theorems~\ref{th:nf-opt-m-fpt} and~\ref{th:nf-pes-m-fpt}.
\end{proof}

%% ---------------------------------------------------------------------
\subsection{The dimension}\label{subsec:sf-excess}
%% ---------------------------------------------------------------------

Under the normalization of Lemma~\ref{lem:sf-normal}, i.e., $\rank(B_f)=m_f\le n_f$,
the primal dimension~${n_f-\rank(B_f)=n_f-m_f}$ is the difference between the number of variables and constraints of the follower's problem.

\begin{theorem}\label{th:sf-opt-n-m-xp}
  In the optimistic scenario, bilevel linear optimization with a lower level
  in standard form is in~$\XP$ with respect to the dimension
  $n_f-\rank(B_f)$.
\end{theorem}

\begin{proof}
  Membership in~$\NP$ of bilevel linear optimization with a follower's problem in
  standard form in the optimistic scenario can be shown by using an optimal
  basis of the follower's problem as a certificate and checking the
  solvability of a linear system of polynomial size, which contains the
  bound~$\theta$ of the decision version~\cite[Theorem~1]{Buchheim2023BilevelInNP}.
  Due to Lemma~\ref{lem:sf-normal}, we can assume that $\rank(B_f)=m_f$; this does
  not change~$n_f-\rank(B_f)$ by Remark~\ref{rem:normal-params}. Thus, a basis
  of~$B_f$ is an index set $\mathcal B\subseteq[n_f]$ with $|\mathcal
  B|=m_f$, and the total number of potential bases is bounded by
  \[
    \textstyle\binom{n_f}{m_f}=\binom{n_f}{n_f-m_f}\le n_f^{\,n_f-\rank(B_f)}.
  \]
  Enumerating all such index sets and checking the corresponding linear
  systems yields an $\XP$-algorithm with respect to $n_f-\rank(B_f)$.
\end{proof}

\begin{corollary}\label{cor:sf-n-m}
  For bilevel linear optimization with a lower level in standard form, the
  following holds:
  \begin{enumerate}[(i)]
    \item In the optimistic scenario, the problem is $\WP$-hard with respect
      to the dimension $n_f-\rank(B_f)$.
    \item In the pessimistic scenario, the problem is $\NP$-hard even if
      $n_f-\rank(B_f)=6$. In particular, it is \paraNP-hard with respect to
      $n_f-\rank(B_f)$.
  \end{enumerate}
\end{corollary}

\begin{proof}
  By Lemma~\ref{lem:transform} (transformation $\NF\to\SF$), every instance
  with a lower level in natural form can be transformed in polynomial time
  into an equivalent instance in the same
  scenario with a lower level in standard form, with~$n_f'-\rank(B_f')=(2n_f+m_f)-m_f=2n_f$ by
  Table~\ref{tab:transformations}. Hence, every hardness result for the
  natural form with respect to~$n_f$ transfers to the standard form with
  respect to $n_f-\rank(B_f)$, in the same scenario, and the statements
  follow from Theorem~\ref{th:nf-opt-n-wp} and
  Proposition~\ref{prop:nf-n-pes-np}.
\end{proof}

%% =====================================================================
%% Section 5: Conclusion
%% =====================================================================
\section{Conclusion}\label{sec:conclusion}

We have studied the parameterized complexity of bilevel linear optimization
with respect to parameters of the follower's problem, distinguishing between
the natural and the standard form of the follower's linear program and
between the optimistic and the pessimistic scenario.
Table~\ref{tab:results} summarizes our results. For the natural form,
the problem is fixed-parameter tractable with respect to the number of
follower constraints in both scenarios, while it is $\WP$-complete with
respect to the number of follower variables in the optimistic scenario and even~$\paraNP$-hard in the pessimistic scenario.
With respect to the dual dimension, the problem in natural form is in~$\XP$ in both scenarios.
For standard form, the roles of the parameters are permuted with regard to the parameterized complexity; the number of constraints corresponds to the dual dimension in natural form, the number of variables corresponds to the number of constraints in natural form, and the dimension corresponds to the number of variables in natural form.
This partly matches the change of parameters in the standard transformations between the forms (see Lemma~\ref{lem:transform}), although only part of the results could be proven this way.
Our results show that the parameterized complexity of bilevel linear
optimization depends decisively on the form in which the follower's problem
is given.

\begin{table}[t]
  \caption{Parameterized complexity of bilevel linear optimization with
    respect to parameters of the follower's problem. Results marked
    by~$\star$ are new; results marked by~$\dagger$ follow from other results
    using the transformations of Section~\ref{subsec:prelim-norm}; all
    other results are known from the literature. By
    Remark~\ref{rem:normal-params}, the parameter $m_f$ is equivalent to
    $m_f+n_f$ for the natural form, and $n_f$ is equivalent to $n_f+m_f$ for
    the standard form.}
  \label{tab:results}
  \centering
  \small
  \begin{tabular}{@{}l@{\hspace{3em}}l@{\hspace{3em}}ll@{\hspace{3em}}ll@{}}
    \toprule
    form & parameter & optimistic & reference & pessimistic & reference\\
    \midrule
    natural
      & $m_f$
      & \FPT\newres{} & Thm.~\ref{th:nf-opt-m-fpt}
      & \FPT\newres{} & Thm.~\ref{th:nf-pes-m-fpt}\\
      \cdashline{2-6}
      & $n_f$
      & $\XP$ & Prop.~\ref{prop:nf-opt-n-xp}, \cite{LiuSpencer1995few,Deng1998BilevelNPhard}
      & \paraNP-hard & Prop.~\ref{prop:nf-n-pes-np}, \cite{ketkov2025notecomplexitybilevellinear}\\
      &
      & $\WP$-complete\newres{} & Thm.~\ref{th:nf-opt-n-wp}
      & & \\
      \cdashline{2-6}
      & $m_f-\rank(B_f)$
      & $\XP$\newres{} & Thm.~\ref{th:nf-opt-m-n-xp}
      & $\XP$\newres{} & Thm.~\ref{th:nf-pess-m-n-xp} \\
      &
      & $\WP$-hard\derived{} & Cor.~\ref{cor:nf-m-n}
      & $\WP$-hard\derived{} & Cor.~\ref{cor:nf-m-n} \\
    \midrule
    standard
      & $m_f$
      & $\XP$\derived{} & Prop.~\ref{prop:sf-m-xp}
      & $\XP$\derived{} & Prop.~\ref{prop:sf-m-xp}\\
      &
      & $\WP$-complete\newres{} & Thm.~\ref{th:sf-m-wp}
      & $\WP$-hard\newres{} & Thm.~\ref{th:sf-m-wp}\\
      \cdashline{2-6}
      & $n_f$
      & \FPT\derived{} & Thm.~\ref{th:sf-n-fpt}
      & \FPT\derived{} & Thm.~\ref{th:sf-n-fpt}\\
      \cdashline{2-6}
      & $n_f-\rank(B_f)$
      & $\XP$\newres{} & Thm.~\ref{th:sf-opt-n-m-xp}
      & \paraNP-hard\derived{} & Cor.~\ref{cor:sf-n-m}\\
      &
      & $\WP$-hard\derived{} & Cor.~\ref{cor:sf-n-m}
      & & \\
    \bottomrule
  \end{tabular}
\end{table}

The -- to some extent -- interchanged roles of $n_f$ and~$m_f$ can be partly explained by the
structure of the follower's bases. After normalization
(Lemmas~\ref{lem:sf-normal} and~\ref{lem:nf-normal}), a basis in natural form
is a set of~$n_f$ out of~$m_f$ constraints, whereas a basis in standard form
is a set of $m_f$ out of $n_f$ variables. The parameter that counts the
ground set, namely $m_f$ for the natural and $n_f$ for the standard form,
bounds the number of all candidate bases and yields fixed-parameter
tractability. The parameter that counts the size of a basis, as well as the
dual dimension and the dimension, which count the elements outside a basis,
only yield a polynomial number of bases for every fixed value, which leads at most to
membership in~$\XP$, unless~$\FPT=\WP$.
A difference between the
scenarios thus only arises with respect to~$n_f$ in natural form and to the
dimension in standard form, where the optimistic problem is in~$\XP$, whereas
the pessimistic problem is $\paraNP$-hard.
We did not manage to entirely close the gap between~$\WP$ and~$\XP$ in all considered cases, but we determined for all problems in~$\XP$ whether they belong to~$\FPT$ or not, unless~$\FPT=\WP$.

\appendix

%% =====================================================================
%% Appendix A: Auxiliary problems
%% =====================================================================
\section{Auxiliary results}\label{app:aux}

This appendix collects the auxiliary results on systems of linear
inequalities and on Boolean circuits that are used in
Sections~\ref{sec:nf} and~\ref{sec:sf}. We use the notation for numbered
systems from Section~\ref{subsec:prelim-pc}; in addition,~$\copies{L}{t}$
denotes the system in which every inequality of a system~$L$ appears
$t$~times.
To start with, it is known from the literature that the following problem is $\WP$-complete~\cite{abrahamson1989,abrahamson1995wp}:

\paramproblem{\kLI}
  {Numbered system $L\colon(\alpha^{(j)})^\top v\le a_j$, $j\in[m]$,
   of rational linear inequalities in variables~$v\in\R^p$; parameter $k\in\N$.}
  {Is there a set $D\subseteq[m]$ with $|D|\le k$ such that
   $L[[m]\setminus D]$ is feasible?}
\noindent We use a variant of \kLI defined in Section~\ref{subsec:prelim-pc}, in which an index set of size exactly~$k$
decides which inequalities are imposed. \pagebreak[1]

\begin{lemma}\label{lem:kadd}
  The problem \kALLI is $\WP$-complete.
\end{lemma}

\begin{proof}
  We first show how to bound the solutions of the systems involved in \kALLI.
  Given an instance of \kALLI, every feasible subsystem of the input inequalities has a rational solution whose encoding length is bounded by a polynomial in the encoding length of the input~\cite[Ch.~10]{schrijver1986theory}.
  Consequently, we can compute in polynomial time a number~$M\in\Q$ of polynomial encoding length such that every feasible subsystem has a solution~$v$ satisfying all inequalities $(\alpha^{(j)})^\top v\le M$ and $(\beta^{(j)})^\top v\le M$, $j\in[m]$, that occur in the input.
  Without loss of generality,~$M\ge a_j$ and $M\ge b_j$ for all $j\in[m]$.

  To show that \kALLI belongs to $\WP$,
  we reduce it to \kLI. Given $(L_1,L_2,L_3,k)$,
  we introduce new variables $z\in\R^m$ and define the system
  \begin{align*}
    L'\coloneqq{}
      & \copies{L_1}{k+1} \cup \copies{\big\{(\alpha^{(j)})^\top v\le a_j+(1-z_j)(M-a_j),\ (\beta^{(j)})^\top v\le b_j+z_j(M-b_j)\ \big|\ j\in[m]\big\}}{k+1} \\
      & \textstyle \cup \copies{\big\{0\le z_j\le 1
        \ \ \big|\ j\in[m]\big\}}{k+1} \cup\copies{\Big\{\sum_{j=1}^m z_j=k\Big\}}{k+1} \cup\big\{z_j\le 0\ \big|\ j\in[m]\big\},
  \end{align*}
  where the equation is written as two inequalities, and keep the parameter~$k$.
  Since every inequality of~$L'$ other than~$z_j\le 0$ appears $k+1$ times, deleting at most~$k$ inequalities can only remove inequalities~$z_j\le 0$ for~$j$ in some set~$J$ with~$|J|\le k$.
  The remaining system forces~$z_j=0$ for~$j\notin J$; together with~$\sum_j z_j=k$ and~$z\le 1$, this implies~$|J|=k$ and~$z_j=1$ for~$j\in J$.
  The system then reduces to the set~$L_1$, the inequalities~$(\alpha^{(j)})^\top v\le a_j$ for $j\in J$, the inequalities~$(\beta^{(j)})^\top v \leq b_j$ for~$j\in[m]\setminus J$, as well as $(\alpha^{(j)})^\top v\le M$ for $j\notin J$ and~$(\beta^{(j)})^\top v\leq M$ for~$j\in J$.
  With a suitable choice of~$M$, as described above, this system is feasible if and only if $L_1\cup L_2[J]\cup L_3[[m]\setminus J]$ is feasible.
  The construction is polynomial, so this is an~\FPT-reduction.

  Finally, $\WP$-hardness follows from the fact that \kLI is a special case of \kALLI, by setting~$L_1=\emptyset$,~$L_3=L\cup T$ and~$L_2=T'$ for lists~$T$ and~$T'$ of~$k$ and~$|L|+k$ trivially satisfied inequalities~$0^\top v \leq 0$, respectively.
\end{proof}

Our $\WP$-hardness proofs use the following well-known polynomial encoding of Boolean
circuits by rational linear inequalities.

\begin{lemma}\label{lem:circuit}
  For a Boolean circuit~$C$ with input gates $X_1,\dots,X_q$, there exists an equivalent circuit with the same input gates which can be constructed from~$C$ in polynomial time, where all gates~$g_1,\dots,g_r$ have fan-in at most two.
  Let $g_1,\dots,g_r$ be listed in topological order,
  where $g_r$ is the output gate.
  Let~$L_C(u,\omega)$ denote the system in
  variables $u\in\R^q$ and $\omega\in\R^r$ consisting of $0\le\omega\le 1$,
  $\omega_r=1$, and, for each gate~$g_j$ with inputs~$\mu,\mu_1,\mu_2\in\{u_1,\dots,u_q,\omega_1,\dots,\omega_{j-1}\}$,
  \[
    \begin{array}{@{}ll@{}}
      \omega_j=1-\mu & \text{if } g_j=\neg\mu,\\[0.5ex]
      \omega_j\le\mu_1,\ \ \omega_j\le\mu_2,\ \ \omega_j\ge\mu_1+\mu_2-1 & \text{if } g_j=\mu_1\wedge\mu_2,\\[0.5ex]
      \omega_j\ge\mu_1,\ \ \omega_j\ge\mu_2,\ \ \omega_j\le\mu_1+\mu_2 & \text{if } g_j=\mu_1\vee\mu_2.
    \end{array}
  \]
  Then $L_C$ can be computed in polynomial time, and for every
  $u\in\{0,1\}^q$, the system $L_C(u,\omega)$ has a solution~$\omega$ if and
  only if the assignment $X=u$ satisfies~$C$. In this case, the solution is
  unique and $\omega_j$ is the value of gate~$g_j$.
\end{lemma}

\begin{proof}
    Every Boolean circuit can be transformed in polynomial time into one with the same inputs and the same satisfying assignments in which every gate has fan-in at most two, by replacing each~$\wedge$- or~$\vee$-gate of larger fan-in by a binary tree of gates of the same type.
    
  Let $u\in\{0,1\}^q$ and consider the system without the constraint
  $\omega_r=1$. By induction along the topological order, assume that
  $\omega_1,\dots,\omega_{j-1}$ are uniquely determined and binary, so that
  the inputs of~$g_j$ are binary. If $g_j=\neg\mu$, then $\omega_j=1-\mu$. If
  $g_j=\mu_1\wedge\mu_2$, then $\omega_j\le 0$ if $\mu_1=0$ or $\mu_2=0$, and
  $\omega_j\ge 1$ if~$\mu_1=\mu_2=1$; together with $0\le\omega_j\le 1$, this
  yields $\omega_j=\mu_1\wedge\mu_2$. Symmetrically, $\omega_j=\mu_1\vee\mu_2$
  for~$\vee$-gates. Hence the system has a unique solution, given by the gate
  values, and adding $\omega_r=1$ keeps it feasible if and only if the circuit
  evaluates to~$1$.
\end{proof}

%% =====================================================================
%% AI declaration
%% =====================================================================
\section*{Declaration of generative AI and AI-assisted technologies in the manuscript preparation process}

During the preparation of this work, the authors used Claude Opus 5.5 (Anthropic) to improve the structure, language, and presentation of the manuscript and to assist with drafting the introduction and the literature review. After using this tool, the authors reviewed and edited the content as needed and take full responsibility for the content of the published article.

\bibliographystyle{abbrvnat}
\bibliography{par-blp-references}

\end{document}